\documentclass[12pt]{article}

\usepackage[english]{babel}
\usepackage{amsmath}
\usepackage{amssymb,amsfonts,amsthm}
\usepackage{tikz,color,pgf,graphicx,url,cite}
\usepackage{xspace}
\usepackage{soul}

\usetikzlibrary{calc}
\usetikzlibrary{decorations.pathreplacing}
\usetikzlibrary{decorations.pathmorphing}

\usepackage{enumerate}
\usepackage[T1]{fontenc}
\usepackage{lmodern}
\usepackage{microtype}
\usepackage{xcolor}
\usepackage{float}
\usepackage[font=small]{caption}
\usepackage{hyperref}
\hypersetup{
	colorlinks   = true,
	urlcolor     = black,
	linkcolor    = black,
	citecolor   = black
}

\usepackage[
top=3cm,
bottom=3cm,
inner=2.6cm,
outer=2.6cm,
footskip=40pt
]{geometry}

\newtheorem{theorem}{Theorem}[section]
\newtheorem{corollary}[theorem]{Corollary}
\newtheorem{lemma}[theorem]{Lemma}
\newtheorem{proposition}[theorem]{Proposition}

\newtheorem{problem}{Problem}

\newtheorem{definition}[theorem]{Definition}
\newtheorem{remark}[theorem]{Remark}

\def\cp{\,\square\,}

\definecolor{doicolor}{rgb}{0.00,0.35,0.65}
\newcommand{\doi}[1]{\href{https://doi.org/#1}{\textcolor{doicolor}{\nolinkurl{doi:#1}}}}
\newcommand{\doie}[2]{\href{https://doi.org/#1}{\textcolor{doicolor}{\nolinkurl{doi:#2}}}}

\newcommand{\cF}{{\cal F}}

\DeclareMathOperator{\diam}{diam}
\DeclareMathOperator{\ex}{ex}
\DeclareMathOperator{\girth}{g}

\newcommand{\mv}[1]{\mathrm{f}\mu^{(#1)}}
\newcommand{\kgl}{\kappa_{\rm g}}
\newcommand{\kg}{\kappa_{\rm g}^{+}}
\newcommand{\kgm}{\kappa_{\rm g}^{-}}
\newcommand{\mvt}[1]{\mathrm{f}\mu_t^{(#1)}}
\newcommand{\mvo}[1]{\mathrm{f}\mu_o^{(#1)}}
\newcommand{\mvd}[1]{\mathrm{f}\mu_d^{(#1)}}
\DeclareMathOperator{\gp}{gp}
\newcommand{\cod}{c^{+}}
\newcommand{\codm}{c^{-}}

\tikzstyle{vertex}=[circle, draw, inner sep=0pt, minimum size=6pt]

\title{Co-degree conditions for fault-tolerant\\
mutual-visibility problems in graphs of diameter two}

\author{
Serafino Cicerone\thanks{Email: \texttt{serafino.cicerone@univaq.it}}
\\[6pt]
\normalsize Department of Information Engineering, Computer Science, and Mathematics\\
\normalsize University of L'Aquila, Italy
}

\date{}

\begin{document}

\maketitle

\begin{abstract}
Let $G$ be a connected graph and let $k$ be a nonnegative integer.
A set $X\subseteq V(G)$ is a $k$-fault-tolerant mutual-visibility set
if every two non-adjacent vertices of $X$ are joined by at least $k+1$
pairwise internally vertex-disjoint shortest paths whose internal vertices
lie outside $X$. We introduce the total, outer and dual variants by imposing
the same requirement on different classes of vertex pairs. In each case
we seek the maximum cardinality of a feasible set, when one exists.
If $G$ has diameter two, the requirement is equivalent to the existence
of at least $k+1$ common neighbours outside $X$ for each prescribed pair.

For the Johnson graph $J(n,2)$, $n\ge5$, we characterize the feasible
sets for all four problems by restrictions on four-vertex subgraphs of
an auxiliary graph. For $k=0,1,2,3$, the $k$-fault-tolerant mutual-visibility
number equals the Tur\'an number of $K_4$, $K_4-e$, $\{C_3,C_4\}$ and
$P_4$, respectively. For $k\ge4$ it equals $n-1$, and no total or dual
set exists. For Kneser graphs $K(n,\ell)$ of diameter two, we determine
the least $k$ for which the $k$-fault-tolerant mutual-visibility number
equals the clique number and express the total parameter in terms of
$(k+1)$-fold coverings. All four parameters equal $\binom{n}{\ell}-2\ell-k$
for $\ell\ge2$ and $n\ge\ell(2\ell+k)$. For $\ell=2$ and $k\ge1$ we
determine their common value for every $n\ge2k+6$. We also characterize
the feasible sets in complete multipartite graphs.
\end{abstract}

\medskip\noindent
{\sloppy
\textbf{Keywords:} mutual-visibility; fault-tolerance; strongly regular graph; Johnson graph;
Kneser graph; Tur\'an number; covering design
\par}

\medskip\noindent
\textbf{Mathematics Subject Classification (2020)}\quad 05C12, 05C35, 05C69, 05C76, 05B40

%%%%%%%%%%%%%%%%%%%%%%%%%%%%%%%%%%%%%%%%%%
\section{Introduction}
%%%%%%%%%%%%%%%%%%%%%%%%%%%%%%%%%%%%%%%%%%

Given a connected graph $G$ and a set $X\subseteq V(G)$, two vertices $u,v\in V(G)$ are
\emph{$X$-visible} if there is a shortest $u,v$-path whose internal vertices avoid $X$. The set $X$
is a \emph{mutual-visibility set} if every two vertices of $X$ are $X$-visible, and the
\emph{mutual-visibility number} $\mu(G)$ is the cardinality of a largest such set. The notion was
introduced by Di Stefano~\cite{distefano-2022}. Maximizing $|X|$ subject
to these path constraints leads to several classical extremal problems.
For example, on Cartesian products of complete graphs one obtains
instances of Zarankiewicz's problem~\cite{cicerone-2023}. Related
visibility problems lead to Tur\'an-type questions on hypergraphs
and line graphs~\cite{Bujtas-2025,cicerone-2024b}.

The effect of a vertex failure is already apparent on the four-cycle
$u,a,v,b,u$. For $X=\{u,v\}$, the two shortest $u,v$-paths have
distinct internal vertices $a$ and $b$, both outside $X$. Hence $u$
and $v$ remain $X$-visible if either $a$ or $b$ fails. The larger set
$X'=\{u,v,a\}$ is also a mutual-visibility set. Now, however, only the
path through $b$ avoids $X'$ internally, so the failure of $b$ destroys
the visibility of $u$ and $v$ with respect to $X'$.

Cicerone, Di Stefano, Klav\v{z}ar and Zhang~\cite{ftmv-2026} introduced
\emph{fault-tolerant mutual-visibility}. For an integer $k\ge0$, every
non-adjacent pair in $X$ must admit $k+1$ pairwise internally
vertex-disjoint geodesics with all internal vertices outside $X$.
Equivalently, after the deletion of any set of at most $k$ vertices
outside $X$, each such pair $u,v$ must still be joined by a path
of length $d_G(u,v)$ avoiding $X$ internally. We prove this equivalence
in Section~\ref{sec:notation} in a form that also applies to the three
variants introduced here. The maximum cardinality $\mv{k}(G)$ of such
a set satisfies $\mv{0}(G)=\mu(G)$.

In~\cite{ftmv-2026} the problem was shown to be NP-hard for every fixed $k\ge 1$, the graphs with
$\mv{k}(G)=n(G)-t$, $t\le k+1$, were characterized, and exact values were obtained for grid-like
networks and for two families of diameter-two graphs, namely the Hamming graphs $K_m\cp K_n$ and the
direct products $K_m\times K_n$. One of the open directions explicitly raised there is to compute
$\mv{k}$, $k\ge 1$, on the many classes for which $\mu$ is already known, such as Cartesian
products~\cite{cicerone-2023}, hypercube-like graphs~\cite{cicerone-2025b}, distance-hereditary
graphs~\cite{cicerone-2025a}, and Kneser and Johnson graphs~\cite{boruzanli-2024,cicerone-2024b}.

We study these questions on graphs of diameter two. In this setting
the geodesics joining non-adjacent vertices $u,v$ correspond bijectively
to their common neighbours. The condition for the pair therefore becomes
\[
 \bigl|(N_G(u)\cap N_G(v))\setminus X\bigr|\ge k+1.
\]
Even at $k=0$, maximizing $|X|$ subject to these local conditions
is APX-hard on graphs of diameter two~\cite{bilo-2026}. This motivates
the search for exact results on structured classes of graphs.

The total, outer and dual variants of mutual-visibility were introduced
in~\cite{CiDiDrHeKlYe-2023} for $k=0$. We extend them to arbitrary $k$
by specifying the non-adjacent pairs to which the path condition applies
(Definition~\ref{def:variety}). The total variant tests all such pairs,
the outer variant tests those with at least one endpoint in $X$, and
the dual variant tests those with both endpoints in $X$ or both outside
$X$. The endpoints of the pair under consideration are always protected
from failure. For $k\ge1$ the total and dual variants may have no
feasible set, even when the empty set is allowed.

\paragraph{Two extremal problems on the same vertex set.}
The complementary graphs $J(n,2)$ and $K(n,2)$ illustrate how the same
co-degree condition can lead to different extremal problems. Identify
their vertices with the edges of $K_n$, and let $H$ be the spanning
subgraph with edge set $X$. A nonedge of $J(n,2)$ consists of two
disjoint edges of $K_n$. Their common neighbours are the four
edges with one endpoint on each of them. In $K(n,2)$ a
nonedge consists of two incident edges, and their common neighbours
are precisely the edges disjoint from all three endpoints.
Thus the Johnson condition restricts the edges of $H$ \emph{within}
four-element sets, whereas the Kneser condition counts edges of
$\overline H$ \emph{outside} three-element sets.

For $J(n,2)$ with $n\ge5$, the reduction of each of the four problems
to an extremal graph problem at $k=0$ is due to~\cite{cicerone-2024b}
(see also~\cite{boruzanli-2024}).
Section~\ref{sec:johnson} determines how the forbidden subgraphs change
with $k$ (Theorems~\ref{thm:johnson} and~\ref{thm:johnson-variety}).
For instance, at $k=2$ the mutual-visibility condition forbids a
four-cycle and a triangle with a pendant edge. Triangles may still
occur as isolated components. We prove that allowing these components
does not increase the maximum number of edges, which is therefore
$\ex(n;\{C_3,C_4\})$. This identity also connects fault-tolerant
mutual-visibility to a classical conjecture of Erd\H{o}s on graphs of
girth at least five. A recent result of Nagy~\cite{nagy-2026}, disproving
the conjecture, implies that restricting the auxiliary graph $H$ to be
bipartite precludes asymptotic optimality for $k=2$ (Remark~\ref{rem:hierarchy}).
Table~\ref{tab:johnson-variety} gives the four
parameters for all $n\ge5$ and $k\ge0$.

For $K(n,\ell)$, $\ell\ge2$ and $n\ge3\ell-1$, we determine the least
$k$ for which $\mv{k}$ equals the clique number
(Theorem~\ref{thm:kneser-threshold}). Call an $\ell$-set \emph{omitted} if it
does not belong to $X$. In the total variant the complements of the
omitted $\ell$-sets must form a $(k+1)$-fold covering of the
$(2\ell-1)$-subsets of $[n]$ (Theorem~\ref{thm:kneser-total}).
Whenever such a covering exists, its minimum size is $2\ell+k$ exactly when
$n\ge\ell(2\ell+k)$ (Theorem~\ref{thm:kneser-covering}).
In that range we prove that every $k$-fault-tolerant mutual-visibility
set omits at least $2\ell+k$ vertices. Consequently all four parameters equal
$\binom n\ell-2\ell-k$ (Theorem~\ref{thm:kneser-main}), extending the
result for $k=0$ of~\cite{boruzanli-2024}. For $\ell=2$ and $k\ge1$
the four parameters still coincide at $n=2k+7$ and $n=2k+6$, where
the number of omissions increases to $k+5$ and $k+6$, respectively
(Theorem~\ref{thm:kneser-frontier}).

\paragraph{General bounds and computations.}
For a non-adjacent pair $u,v$, let $\kgl(u,v)$ be the maximum number of
pairwise internally vertex-disjoint $u,v$-geodesics. Section~\ref{sec:geodesic}
shows that $\mv{k}(G)=\omega(G)$ whenever $k$ is at least the maximum
$\kg(G)$ of these numbers. The improvement over the maximum-degree bound
in~\cite{ftmv-2026} can be arbitrarily large. Section~\ref{sec:diam2}
relates this bound to co-degrees. In a connected non-complete strongly
regular graph with $c$ common neighbours per non-adjacent pair,
$\mv{c-1}(G)$ is the general position number of $G$.
Section~\ref{sec:multipartite} characterizes the feasible sets for
complete multipartite graphs and gives an explicit formula for
$\mv{k}$ in the bipartite case. Section~\ref{sec:conclusion} discusses
further questions.

We use the integer programs of Section~\ref{sec:diam2} to check the
Johnson formulas on small instances, compute the entries of
Table~\ref{tab:kneser} for $K(n,2)$ outside the range of our theorems
and verify the multipartite examples. The proof of
Theorem~\ref{thm:kneser-frontier} uses a separate exhaustive enumeration
for six base cases.

%%%%%%%%%%%%%%%%%%%%%%%%%%%%%%%%%%%%%%%%%%
\section{Preliminaries}\label{sec:notation}
%%%%%%%%%%%%%%%%%%%%%%%%%%%%%%%%%%%%%%%%%%

All graphs are finite, simple and undirected. We assume that the graph $G$
on which visibility is studied is connected. Auxiliary graphs, including
the graphs $H_X$ of Section~\ref{sec:johnson}, may be disconnected.
Throughout, $k$ is a nonnegative integer and a pair consists of two
distinct vertices. We write $[n]=\{1,\ldots,n\}$ and $\binom{S}{j}$ for
the family of all $j$-element subsets of $S$.
The order and size of $G$ are $n(G)=|V(G)|$ and $e(G)=|E(G)|$.
For $v\in V(G)$, $N_G(v)$ is its open neighbourhood and
$\deg_G(v)=|N_G(v)|$. We denote the maximum degree by $\Delta(G)$.
For $W\subseteq V(G)$, $G[W]$ is the subgraph induced by $W$.
A shortest $u,v$-path, or \emph{geodesic}, has length $d_G(u,v)$.
The diameter $\diam(G)$ is the maximum distance between two vertices.
A pair $uv\in E(\overline G)$ is called a \emph{nonedge} of $G$.

\begin{definition}[Fault-tolerant mutual-visibility~\cite{ftmv-2026}]\label{def:ftmv}
Let $k\ge 0$. A set $X\subseteq V(G)$ is a \emph{$k$-fault-tolerant mutual-visibility set}
(\emph{$k$-ftmv set}) if for any non-adjacent $u,v\in X$ there exist $k+1$ pairwise internally vertex-disjoint
shortest $u,v$-paths $Q_i$, $i\in[k+1]$, such that $V(Q_i)\cap X=\{u,v\}$. The cardinality of a
largest $k$-ftmv set of $G$ is denoted by $\mv{k}(G)$, and a largest $k$-ftmv set is called a
$\mv{k}(G)$-set.
\end{definition}

To treat all four problems uniformly, let $X\subseteq V(G)$ and
consider an arbitrary nonedge $uv$ of $G$. For a $u,v$-geodesic $Q$
write $I(Q)=V(Q)\setminus\{u,v\}$. Define $p_X(u,v)$ to be the maximum
cardinality of a family $\mathcal Q$ of $u,v$-geodesics in $G$ satisfying
\[
 I(Q)\cap X=\emptyset\quad(Q\in\mathcal Q),\qquad
 I(Q)\cap I(Q')=\emptyset\quad(Q,Q'\in\mathcal Q,\ Q\ne Q').
\]
The empty family is allowed. Thus $p_X(u,v)=0$ if every $u,v$-geodesic
has an internal vertex in $X$. Adjacent vertices remain visible under
all failures away from the endpoints, so no path count is needed for them.

For a nonedge $uv$, put $r_X(u,v)=|\{u,v\}\cap X|$. Given
$R\subseteq\{0,1,2\}$, consider the condition
\[
 p_X(u,v)\ge k+1\qquad
 \text{for every }uv\in E(\overline G)\text{ with }r_X(u,v)\in R.
\]
Thus $R$ specifies the allowed numbers of endpoints in $X$ for the
pairs to be tested. Definition~\ref{def:ftmv} uses $R=\{2\}$.

\begin{definition}[Total, outer and dual mutual-visibility]\label{def:variety}
Let $G$ be a connected graph, $X\subseteq V(G)$ and $k\ge0$.
We call $X$ a \emph{$k$-fault-tolerant total mutual-visibility set},
a \emph{$k$-fault-tolerant outer mutual-visibility set} or a
\emph{$k$-fault-tolerant dual mutual-visibility set}, respectively,
if $p_X(u,v)\ge k+1$ for every nonedge $uv$ with $r_X(u,v)\in R$,
where $R$ is given in the corresponding row of the table.
The last column gives the notation for the maximum cardinality of
such a set, when one exists.
\[
\begin{array}{lclc}
 \text{Variant and abbreviation} & R & \text{Nonedges to be tested} & \text{Maximum}\\ \hline
 \text{Total }(k\text{-fttmv}) & \{0,1,2\} & \text{all nonedges} & \mvt{k}(G)\\
 \text{Outer }(k\text{-ftomv}) & \{1,2\} & u\in X\text{ or }v\in X & \mvo{k}(G)\\
 \text{Dual }(k\text{-ftdmv}) & \{0,2\} & u\in X\iff v\in X & \mvd{k}(G)
\end{array}
\]
\end{definition}

At $k=0$ we recover $\mu(G)$ and the three parameters $\mu_t(G)$,
$\mu_o(G)$ and $\mu_d(G)$ of~\cite{CiDiDrHeKlYe-2023}.

\paragraph{Visibility after vertex failures.}
For each nonedge $uv$, the inequality $p_X(u,v)\ge k+1$ is equivalent
to the following requirement. For every
$Y\subseteq V(G)\setminus(X\cup\{u,v\})$ with $|Y|\le k$, there is
a $u,v$-path in $G-Y$ of length $d_G(u,v)$ whose interior avoids $X$.
In particular, when a tested endpoint lies outside $X$, it is still
protected. The length is always measured before any deletions.

To see this, we adapt the shortest-path form of Menger's
theorem~\cite{ameur-2000,entringer-1977,lovasz-1978} used
in~\cite{ftmv-2026} for pairs in $X$. Keep exactly the vertices $z$ with
$d_G(u,z)+d_G(z,v)=d_G(u,v)$. Orient each edge between consecutive
distance layers away from $u$, discard edges within a layer and delete
$X\setminus\{u,v\}$. The directed $u,v$-paths in the resulting graph
are precisely the geodesics counted in the definition of $p_X$.
Since $uv$ is a nonedge, directed Menger's theorem identifies $p_X(u,v)$
with the minimum number of internal vertices meeting every such path.
This minimum exceeds $k$ exactly when the stated requirement holds.

\paragraph{Bounds and monotonicity.}
A clique is a set of pairwise adjacent vertices, so it satisfies
Definition~\ref{def:ftmv} vacuously. Writing $\omega(G)$ for the
largest clique size, we recover the bound of~\cite{ftmv-2026}
\begin{equation}\label{eq:omega-lower}
 \omega(G)\le\mv{k}(G) \qquad(k\ge0).
\end{equation}
Increasing $k$ strengthens all four requirements. Each parameter is
therefore non-increasing in $k$ over the range in which it is defined.
In particular,
\begin{equation}\label{eq:monotone}
 \mv{k-1}(G)\ge\mv{k}(G) \qquad(k\ge1).
\end{equation}
If $Y\subseteq X$, then $p_Y(u,v)\ge p_X(u,v)$ for every nonedge.
Moreover, every nonedge in $Y$ is also a nonedge in $X$. Thus
the family of $k$-ftmv sets is closed under taking subsets, that is,
\begin{equation}\label{eq:hereditary}
 X\text{ is a }k\text{-ftmv set},\quad Y\subseteq X
 \quad\Longrightarrow\quad Y\text{ is a }k\text{-ftmv set}.
\end{equation}
We also use the block reduction of~\cite{ftmv-2026}. For $k\ge1$
and $n(G)\ge2$, each $\mv{k}(G)$-set lies in a single block of $G$, and
\begin{equation}\label{eq:blocks}
 \mv{k}(G)=\max_{B\text{ a block of }G}\mv{k}(B).
\end{equation}
Inclusion among the sets $R$ gives, whenever the indicated maxima exist,
\begin{equation}\label{eq:variety-order}
 \mvt{k}(G)\le\mvd{k}(G)\le\mv{k}(G) \qquad\text{and}\qquad
 \mvt{k}(G)\le\mvo{k}(G)\le\mv{k}(G).
\end{equation}

\paragraph{Existence of feasible sets.}
We call a parameter \emph{undefined} when its feasible family is empty.
For $X=\emptyset$ the mutual and outer conditions are vacuous, while
the total and dual conditions apply to every nonedge. For total
mutual-visibility these pairs are independent of $X$. Since
$p_X(u,v)\le p_\emptyset(u,v)$, a $k$-fttmv set exists precisely
when $\emptyset$ itself is one. In the dual variant a nonempty set
may still be feasible. Selecting exactly one endpoint of a nonedge
exempts that pair from the condition.

For example, on the path $u,w,v$ the only nonedge is $uv$, with
$p_\emptyset(u,v)=1$. Thus $\mvt{1}(P_3)$ is undefined, although
$\mu_t(P_3)=2$. A $1$-ftdmv set must contain exactly one of $u,v$,
while a $1$-ftomv set must avoid both. The set $\{u,w\}$ attains
$\mv{1}(P_3)=\mvd{1}(P_3)=2$, and $\{w\}$ attains $\mvo{1}(P_3)=1$.
These two sets also show that neither the outer nor the dual condition
implies the other.

\paragraph{Graph notation for the applications.}
The \emph{girth} $\girth(G)$ is the length of a shortest cycle in $G$,
with $\girth(G)=\infty$ when $G$ is a forest.
For graphs $F$ and $H$ we say that $H$ \emph{contains $F$} if $F$ is isomorphic to a (not necessarily
induced) subgraph of $H$; otherwise $H$ is \emph{$F$-free}. For a family $\cF$ of graphs,
$\ex(n;\cF)$ denotes the maximum size of an $n$-vertex graph containing no member of $\cF$.
We abbreviate $\ex(n;\{F\})$ to $\ex(n;F)$. We write
$K_n$, $P_n$, $C_n$ for the complete graph, the path and the cycle on $n$ vertices,
$K_{n_1,\dots,n_r}$ for the complete multipartite graph, and $T_3(n)$ for the Tur\'an graph, that
is, the complete $3$-partite graph on $n$ vertices whose parts have sizes $\lfloor n/3\rfloor$ or
$\lceil n/3\rceil$. The \emph{paw} is the graph obtained from $K_3$ by attaching a
pendant edge, and $K_4-e$ (also called the \emph{diamond}) is $K_4$ minus one edge.

We recall the two families of graphs studied in Sections~\ref{sec:johnson}
and~\ref{sec:kneser}. The \emph{Johnson graph} $J(n,2)$, $n\ge 4$, has vertex set
$\binom{[n]}{2}$, two vertices being adjacent when they intersect; it is also known as the
\emph{triangular graph}, and it is isomorphic to the line graph $L(K_n)$. The \emph{Kneser
graph} $K(n,2)$, $n\ge 5$, has the same vertex set, two vertices being adjacent when they are
disjoint; thus $K(n,2)=\overline{J(n,2)}$. Both are strongly regular.

A \emph{strongly regular graph} with parameters $(n,d,a,c)$, denoted
by $\mathrm{SRG}(n,d,a,c)$, is a $d$-regular graph of order $n$ in
which adjacent vertices have exactly $a$ common neighbours and
non-adjacent vertices have exactly $c$ common neighbours. If the
graph is connected and non-complete, the first three vertices of a
shortest path of length at least two show that $c>0$. Hence every
non-adjacent pair is at distance two. We shall use the following
parameters~\cite{brouwer-2022}.
\begin{align}
 J(n,2)&:\quad\mathrm{SRG}\Big(\tbinom n2,\,2(n-2),\,n-2,\,4\Big)
      &&(n\ge4), \label{eq:srg-johnson}\\
 K(n,2)&:\quad\mathrm{SRG}\Big(\tbinom n2,\,\tbinom{n-2}2,\,\tbinom{n-4}2,\,\tbinom{n-3}2\Big)
      &&(n\ge5). \label{eq:srg-kneser}
\end{align}

%%%%%%%%%%%%%%%%%%%%%%%%%%%%%%%%%%%%%%%%%%
\section{Geodesic connectivity and the stabilization threshold}\label{sec:geodesic}
%%%%%%%%%%%%%%%%%%%%%%%%%%%%%%%%%%%%%%%%%%

By~\eqref{eq:omega-lower} and~\eqref{eq:monotone}, the sequence
$(\mv{k}(G))_{k\ge0}$ is non-increasing and bounded below by
$\omega(G)$. Cicerone et al.~\cite{ftmv-2026} proved that it equals
$\omega(G)$ for $k\ge\Delta(G)$. We refine this bound by counting
geodesics between non-adjacent vertices. Two thresholds arise naturally.
The least $k$ for which the maximum cardinality equals $\omega(G)$
may be smaller than the least $k$ for which every feasible set is a clique.

\begin{definition}\label{def:kg}
Write $\kgl(u,v)=p_\emptyset(u,v)$ for the \emph{geodesic connectivity}
of a nonedge $uv$. With $\mathcal{N}=E(\overline G)$, set
\[
 \kgm(G)=\min_{uv\in\mathcal{N}}\kgl(u,v),\qquad
 \kg(G)=\max_{uv\in\mathcal{N}}\kgl(u,v).
\]
These are the minimum and maximum geodesic connectivities, respectively.
For a complete graph we take $\kgm(G)=\infty$ and $\kg(G)=0$.
The \emph{stabilization threshold} is
\[
 k^*(G)=\min\{k\in\mathbb Z_{\ge0}:\mv{k}(G)=\omega(G)\}.
\]
\end{definition}

Applying the total condition to $X=\emptyset$ gives
\begin{equation}\label{eq:kgm}
 \mvt{k}(G)\text{ is defined}\quad\Longleftrightarrow\quad k<\kgm(G).
\end{equation}
For $k<\kgm(G)$, the empty set also satisfies the dual condition.
At the other end of the range, the following proposition ensures
that $k^*(G)$ exists. By~\eqref{eq:omega-lower} and~\eqref{eq:monotone},
once $\mv{k}(G)$ reaches $\omega(G)$ it stays there.

\begin{proposition}\label{prop:kg}
Let $G$ be a connected graph and let $k\ge0$. Every $k$-ftmv set
of $G$ is a clique if and only if $k\ge\kg(G)$. In particular,
\[
 \mv{k}(G)=\omega(G)\quad(k\ge\kg(G)),\qquad
 k^*(G)\le\kg(G)\le\Delta(G).
\]
\end{proposition}

\begin{proof}
If $X$ is a $k$-ftmv set and $u,v\in X$ are non-adjacent, then
\[
 k+1\le p_X(u,v)\le\kgl(u,v)\le\kg(G).
\]
This excludes all such pairs once $k\ge\kg(G)$, while every clique
is feasible at every level. Conversely, if $k<\kg(G)$, choose a nonedge
$uv$ attaining $\kg(G)$. Then $\{u,v\}$ is a $k$-ftmv set, since
$p_{\{u,v\}}(u,v)=p_\emptyset(u,v)$.

For the degree bound, the first internal vertices of the geodesics in
a packing are distinct neighbours of $u$. Reading the paths in reverse
gives the same bound at $v$. Thus
$\kgl(u,v)\le\min\{\deg_G(u),\deg_G(v)\}$.
\end{proof}

The gain over the degree bound in~\cite{ftmv-2026} can be arbitrarily
large. In $K_{1,r}$, $r\ge2$, each pair of leaves has only one geodesic,
whereas the centre has degree $r$. In the Petersen graph $\Pi$ every
nonedge has a unique common neighbour and $\diam(\Pi)=2$, giving
$\kg(\Pi)=1$ despite $\Delta(\Pi)=3$. Hence $\mv{k}(\Pi)=2$ for
$k\ge1$, as found in~\cite{ftmv-2026} (see also Corollary~\ref{cor:moore}).
Girth alone gives no such
control. Joining two vertices by $r\ge2$ otherwise disjoint paths of
the same length $h\ge2$ produces a graph of girth $2h$ with $\kg=r$,
by the paths themselves and the degree bound.

\begin{proposition}\label{prop:dual-exist}
Let $G$ be a graph and $k\ge\kg(G)$. A set $X\subseteq V(G)$ is a $k$-ftdmv set of $G$ if and only
if both $X$ and $V(G)\setminus X$ are cliques of $G$ (one of them possibly empty). Consequently, a
$k$-ftdmv set of $G$ exists if and only if the complement of $G$ is bipartite.
\end{proposition}

\begin{proof}
At these levels $p_X(u,v)\le k$ on every edge $uv$ of $\overline G$.
The dual condition holds precisely when each such edge has one endpoint
in each part of the partition. This is a proper two-colouring of
$\overline G$, and its colour classes are cliques in $G$.
\end{proof}

For example, the endpoints of any edge of $C_4$ and the remaining
two vertices form two cliques. Either clique is a $k$-ftdmv set for all
$k\ge0$, although no $k$-fttmv set exists for $k\ge2$.
The intermediate range $\kgm(G)\le k<\kg(G)$ for dual feasibility
is discussed in Section~\ref{sec:conclusion}.

\begin{remark}\label{rem:kstar}
The inequality $k^{*}(G)\le \kg(G)$ may be strict. For instance $\kg(J(5,2))=4$
by~\eqref{eq:srg-johnson} and Corollary~\ref{cor:diam2-kg} below, while $k^{*}(J(5,2))=3$ by
Theorem~\ref{thm:johnson}. Indeed, at $k=3$ any two non-adjacent
vertices of $J(5,2)$ still form a $3$-ftmv set on their own, since
all four common neighbours are available. On the other hand
$k^{*}(J(6,2))=4=\kg(J(6,2))$, so the bound is sharp.
\end{remark}

For networks of bounded degree this leaves few fault levels to
investigate. Cube-connected cycles and butterflies, studied at level
zero in~\cite{cicerone-2025b}, have maximum degree at most three and
four, respectively. Their fault-tolerant mutual-visibility numbers
therefore stabilize by levels three and four.

\paragraph{Consequences for graph classes.}
A second way to locate the threshold is to apply~\eqref{eq:blocks}.
Since the clique number is also the maximum over the blocks, it suffices
for every block to have stabilized.

\begin{samepage}
\begin{proposition}\label{prop:collapse}
Let $k\ge1$.
\begin{enumerate}
\item[(i)] If $G$ is a block graph, then $\mv{k}(G)=\omega(G)$. In particular,
$\mv{k}(T)=2$ for every nontrivial tree $T$, and
$\mv{k}(L(T))=\Delta(T)$ for every tree $T$ with $\Delta(T)\ge2$.
\item[(ii)] If $G$ is a cactus with at least one edge, then $\mv{k}(G)=3$ if $G$ contains a
triangle and $\mv{k}(G)=2$ otherwise.
\end{enumerate}
\end{proposition}
\end{samepage}

\begin{proof}
(i) The blocks of a block graph are complete and $\mv{k}(K_m)=m$, so the claim follows
from~\eqref{eq:blocks} when $n(G)\ge2$, and directly for $K_1$.
If $\Delta(T)\ge2$, the line graph of the tree $T$ is a block graph whose
blocks are the cliques formed by the edges incident with a vertex $v$ of degree at least two, and
the largest of them has $\Delta(T)$ vertices.

(ii) The blocks of a cactus are single edges and cycles; by~\cite{ftmv-2026},
$\mv{k}(C_3)=3$ and $\mv{k}(C_m)=2$ for $m\ge4$ and $k\ge1$, while $\mv{k}(K_2)=2$.
\end{proof}

The same reduction applies to graph products built along cut vertices. In a corona product
$G\circ H$ with $n(G)\ge2$ every vertex of $G$ is a cut vertex, and in a rooted product of two
graphs with at least two vertices each every copy of the root is a cut vertex;
hence~\eqref{eq:blocks} reduces the computation of $\mv{k}$, $k\ge 1$, on these products to their
blocks.

The bound $k^{*}(G)\le\kg(G)$ can be attained even when $\kg(G)$ is small.
For example, let $m\ge3$. Every non-adjacent pair in $K_m\cp K_3$ has exactly two common neighbours, so that
$\kg(K_m\cp K_3)=2$. Since $\mv{1}(K_m\cp K_3)=m+1>\omega(K_m\cp K_3)=m$
by~\cite{ftmv-2026}, it follows that $k^{*}(K_m\cp K_3)=2$.
In the following sections we use co-degrees to study the values of $k$ preceding stabilization in
several families of diameter-two graphs.

%%%%%%%%%%%%%%%%%%%%%%%%%%%%%%%%%%%%%%%%%%
\section{The co-degree condition in graphs of diameter two}\label{sec:diam2}
%%%%%%%%%%%%%%%%%%%%%%%%%%%%%%%%%%%%%%%%%%

For a nonedge $uv$ of $G$, let $C_{uv}=N_G(u)\cap N_G(v)$ and
call $c(u,v)=|C_{uv}|$ the \emph{co-degree} of $u$ and $v$.
The \emph{maximum co-degree} $\cod(G)$ and the \emph{minimum co-degree}
$\codm(G)$ are taken over the nonedges of $G$. For complete graphs
we set $\cod(G)=0$ and $\codm(G)=\infty$, consistently with
Definition~\ref{def:kg}.

\begin{lemma}\label{lem:diam2}
Let $G$ be a connected graph with $\diam(G)\le2$ and let $X\subseteq V(G)$.
For every nonedge $uv$ of $G$,
\[
 p_X(u,v)=|C_{uv}\setminus X|=c(u,v)-|C_{uv}\cap X|.
\]
Consequently, for each of the four variants, $X$ is feasible at level $k$
if and only if
\[
 |C_{uv}\setminus X|\ge k+1\qquad
 (uv\in E(\overline G),\ r_X(u,v)\in R),
\]
where $R=\{2\}$ for mutual-visibility and $R$ is as in
Definition~\ref{def:variety} for the other three variants.
\end{lemma}

\begin{proof}
For a nonedge $uv$ we have $d_G(u,v)=2$. Its geodesics are precisely
the paths $u,w,v$ with $w\in C_{uv}$. Such a path avoids $X$ internally
if and only if $w\notin X$. Distinct choices of $w$ give internally
vertex-disjoint paths, so the maximum number of these paths equals
$|C_{uv}\setminus X|$. The criterion follows from the definitions.
\end{proof}

\begin{corollary}\label{cor:diam2-kg}
If $\diam(G)\le 2$, then $\kg(G)=\cod(G)$ and $\kgm(G)=\codm(G)$.
Consequently $\mv{k}(G)=\omega(G)$ for every $k\ge \cod(G)$, and $\mvt{k}(G)$ is defined if and
only if $k<\codm(G)$.
\end{corollary}

\begin{proof}
Set $X=\emptyset$ in Lemma~\ref{lem:diam2} and take the two extrema.
The conclusions follow from Proposition~\ref{prop:kg} and~\eqref{eq:kgm}.
\end{proof}

\paragraph{Computations.}
In our first integer program, $x_w\in\{0,1\}$ records membership of $w$
in $X$. For each nonedge $uv$ the available count is the linear expression
$\varphi(u,v)=\sum_{w\in C_{uv}}(1-x_w)$.
The integer $x_u+x_v$ is exactly $r_X(u,v)$, so the four choices of
$R$ translate into the following constraints, with $K=k+1$.
$$\begin{array}{ll}
\varphi(u,v)\ge K(x_u+x_v-1) & \text{(mutual)},\\[2pt]
\varphi(u,v)\ge K & \text{(total)},\\[2pt]
\varphi(u,v)\ge K x_u \ \text{ and } \ \varphi(u,v)\ge K x_v & \text{(outer)},\\[2pt]
\varphi(u,v)\ge K(x_u+x_v-1) \ \text{ and } \ \varphi(u,v)\ge K(1-x_u-x_v) & \text{(dual)}.
\end{array}$$
We maximize $\sum_w x_w$. For $J(n,2)$ our second model uses
Lemmas~\ref{lem:johnson-master} and~\ref{lem:johnson-variety}.
It assigns a binary variable $x_e$ to each $e\in\binom{[n]}2$.
For every $W\in\binom{[n]}4$ and every forbidden edge set
$F\subseteq\binom W2$, we exclude exactly that assignment on $W$ by imposing
\[
 \sum_{e\in F}(1-x_e)+\sum_{e\in\binom W2\setminus F}x_e\ge1.
\]
We used HiGHS through SciPy. We report a
computed maximum as exact when the solver proved optimality, and non-existence when it proved
infeasibility. Five exploratory runs of the second model reached their time limit: the mutual
variant at $(n,k)=(11,2),(10,3),(11,3)$ and the dual variant at $(10,0),(10,1)$.
Feasible solutions from these runs give lower bounds. A separate run proved $d(10)=21$, where
$d(n)$ is defined in Section~\ref{sec:johnson}. On eight small graphs we also checked the first
model against direct enumeration using maximum flows to count internally disjoint shortest paths.
The two methods agreed for each of the four variants at $k=0,\ldots,4$. The scripts and solver
logs are available from the author.

\paragraph{Strongly regular graphs.}
A constant co-degree places a uniform upper bound on the number of
selected common neighbours. The last nonnegative value of this bound
has a geometric interpretation.

\begin{theorem}\label{thm:srg}
Let $G$ be a connected, non-complete $\mathrm{SRG}(n,d,a,c)$ and let $k\ge 0$. Then:
\begin{enumerate}
\item[(i)] $X\subseteq V(G)$ is a $k$-ftmv set of $G$ if and only if
$|N_G(u)\cap N_G(v)\cap X|\le c-k-1$ for all non-adjacent $u,v\in X$;
\item[(ii)] $\mv{k}(G)=\omega(G)$ for every $k\ge c$, that is, $k^{*}(G)\le c$.
\end{enumerate}
\end{theorem}

\begin{proof}
The diameter is two and $|C_{uv}|=c$ on nonedges. Substitution in
Lemma~\ref{lem:diam2} gives (i). For $k\ge c$ the right-hand side
is negative, so a feasible selection contains no nonedge. This gives
(ii) by~\eqref{eq:omega-lower}.
\end{proof}

The only values of $k$ for which $\mv{k}(G)$ can exceed $\omega(G)$
are therefore $0,\ldots,c-1$. The last of these values determines
whether the bound $k^*(G)\le c$ is sharp. Recall that a
\emph{general position set} of $G$ is a vertex set meeting each
geodesic in at most two vertices. The \emph{general position number}
$\gp(G)$ is the maximum cardinality of such a set~\cite{manuel-2018}.

\begin{corollary}\label{cor:gp}
Let $G$ be a connected, non-complete $\mathrm{SRG}(n,d,a,c)$. A set $X\subseteq V(G)$ is a
$(c-1)$-ftmv set of $G$ if and only if it is a general position set of $G$. Consequently,
\begin{equation}\label{eq:gp}
\mv{c-1}(G)=\gp(G) \qquad\text{and}\qquad k^{*}(G)=c \ \Longleftrightarrow\ \gp(G)>\omega(G).
\end{equation}
\end{corollary}

\begin{proof}
By Theorem~\ref{thm:srg}(i) with $k=c-1$, a set $X$ is a $(c-1)$-ftmv set if and only if no two
non-adjacent vertices of $X$ have a common neighbour in $X$. Since $\diam(G)=2$, three vertices
lie on a common shortest path of $G$ exactly when two of them are non-adjacent and the third one
is a common neighbour of theirs; hence the condition says that $X$ is a general position set.
This gives the first equality in~\eqref{eq:gp}. By Theorem~\ref{thm:srg}(ii)
and~\eqref{eq:monotone}, $k^{*}(G)=c$ if and only if $\mv{c-1}(G)>\omega(G)$, which gives the
equivalence.
\end{proof}

Recall that a \emph{Moore graph of diameter two} is a $d$-regular graph of diameter two and girth
five; by the Hoffman--Singleton theorem~\cite{hoffman-1960} these are $\mathrm{SRG}(d^2+1,d,0,1)$ and
exist only for $d\in\{2,3,7\}$ and possibly $d=57$, the cases $d=2,3,7$ being $C_5$, the Petersen
graph and the Hoffman--Singleton graph.

\begin{corollary}\label{cor:moore}
If $\diam(G)=2$ and $\girth(G)=5$, then $\mv{k}(G)=2$ for every $k\ge 1$. In particular, this holds
for every Moore graph of diameter two.
\end{corollary}

\begin{proof}
Two common neighbours of a nonedge would form a four-cycle with its
endpoints. Thus every nonedge has co-degree one by the diameter
assumption. The absence of triangles gives $\omega(G)=2$, and the
result follows from Corollary~\ref{cor:diam2-kg}.
\end{proof}

This includes both $C_5$ and the Petersen graph, treated individually
in~\cite{ftmv-2026}.

%%%%%%%%%%%%%%%%%%%%%%%%%%%%%%%%%%%%%%%%%%
\section{Johnson graphs \texorpdfstring{$J(n,2)$}{J(n,2)}}\label{sec:johnson}
%%%%%%%%%%%%%%%%%%%%%%%%%%%%%%%%%%%%%%%%%%

Fix $n\ge4$. In the line graph description of $J(n,2)$, selecting a
vertex amounts to choosing an edge of $K_n$. We use this correspondence
in both directions.

\begin{definition}\label{def:HX}
For $X\subseteq V(J(n,2))$ let $H_X$ be the graph with $V(H_X)=[n]$ and $E(H_X)=X$; thus the
elements of $[n]$ that belong to no pair of $X$ are isolated vertices of $H_X$. Conversely, every
graph $H$ with $V(H)=[n]$ arises in this way from $X=E(H)$, and $|X|=e(H)$.
\end{definition}

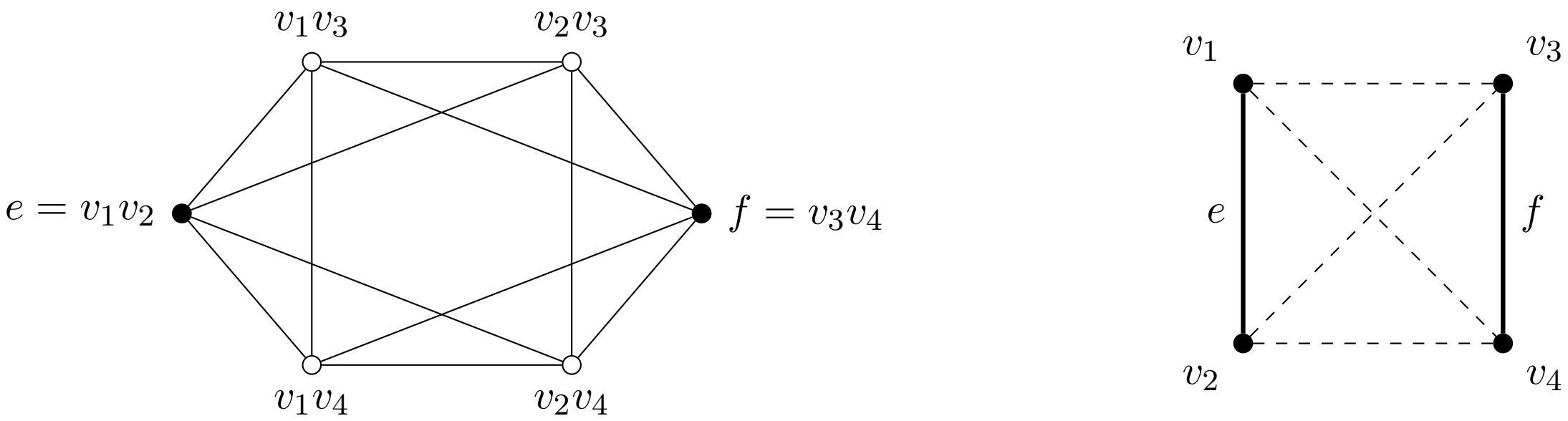
\begin{figure}[!ht]
\centering
\begin{tikzpicture}[
  bv/.style={circle,draw,fill=black,inner sep=1.7pt},
  wv/.style={circle,draw,fill=white,inner sep=1.7pt},
  lab/.style={font=\small}]
% (a) J(4,2): each vertex is adjacent to all the others except the opposite one
\begin{scope}[xshift=4.2cm,yshift=1.2cm]
\node[bv,label={[lab]left:$e=v_1v_2$}]  (e) at (-2.4,0) {};
\node[bv,label={[lab]right:$f=v_3v_4$}] (f) at (2.4,0) {};
\node[wv,label={[lab]above:$v_1v_3$}] (tl) at (-1.2,1.4) {};
\node[wv,label={[lab]above:$v_2v_3$}] (tr) at (1.2,1.4) {};
\node[wv,label={[lab]below:$v_1v_4$}] (bl) at (-1.2,-1.4) {};
\node[wv,label={[lab]below:$v_2v_4$}] (br) at (1.2,-1.4) {};
\draw (e)--(tl) (e)--(bl) (e)--(tr) (e)--(br) (f)--(tl) (f)--(bl) (f)--(tr) (f)--(br);
\draw (tl)--(tr)--(br)--(bl)--(tl);
\node[lab] at (0,-2.45) {(a) $J(4,2)$ and $X=\{e,f\}$};
\end{scope}
% (b) H_X inside K_4
\begin{scope}[xshift=11.6cm]
\node[bv,label={[lab]above left:$v_1$}]  (a1) at (0,2.4) {};
\node[bv,label={[lab]below left:$v_2$}]  (a2) at (0,0) {};
\node[bv,label={[lab]above right:$v_3$}] (a3) at (2.4,2.4) {};
\node[bv,label={[lab]below right:$v_4$}] (a4) at (2.4,0) {};
\draw[very thick] (a1)--(a2) node[midway,left,lab]{$e$};
\draw[very thick] (a3)--(a4) node[midway,right,lab]{$f$};
\draw[dashed] (a1)--(a3) (a2)--(a4) (a1)--(a4) (a2)--(a3);
\node[lab] at (1.2,-1.25) {(b) $H_X$ inside $K_4$};
\end{scope}
\end{tikzpicture}
\caption{The identification of Definition~\ref{def:HX} for $n=4$, with
$[n]=\{v_1,v_2,v_3,v_4\}$. (a) The graph $J(4,2)$ and the set $X=\{e,f\}$ formed by its vertices
$e=v_1v_2$ and $f=v_3v_4$ (black); they are non-adjacent, and their common neighbours are the
four remaining vertices (white), as in~\eqref{eq:common-johnson}. (b) The corresponding graph
$H_X$ on $[n]$, whose edges are $e$ and $f$ (thick); the dashed lines are the four remaining
edges of $K_4$, that is, the white vertices in~(a). For every $n\ge 4$ and every $4$-subset $W$
of $[n]$, the pairs contained in $W$ induce in $J(n,2)$ a copy of the graph in~(a).}
\label{fig:johnson}
\end{figure}

Consider a nonedge of $J(n,2)$, represented by disjoint edges
$e=v_1v_2$ and $f=v_3v_4$ of $K_n$. A common neighbour must use one
endpoint from each, giving the four choices in Figure~\ref{fig:johnson}.
\begin{equation}\label{eq:common-johnson}
 N_{J(n,2)}(e)\cap N_{J(n,2)}(f)
 =\{v_1v_3,\,v_1v_4,\,v_2v_3,\,v_2v_4\}.
\end{equation}
At the opposite extreme, a clique corresponds to pairwise intersecting
edges. If two such edges are $ab,ac$, any edge missing $a$ must be
$bc$, in which case no other edge can be added. Thus the edges lie
in a star or a triangle. A spanning star attains the larger size, so
\begin{equation}\label{eq:omega-johnson}
 \omega(J(n,2))=n-1\qquad (n\ge4).
\end{equation}

\subsection{The mutual-visibility number}\label{sec:johnson-mv}

The following lemma restates the property of being a $k$-ftmv set of $J(n,2)$ as a condition on
the graph $H_X$.

\begin{lemma}\label{lem:johnson-master}
Let $n\ge 4$, $k\ge 0$ and $X\subseteq V(J(n,2))$, and set $H=H_X$. Then $X$ is a $k$-ftmv set of
$J(n,2)$ if and only if
$$e(H[W])\ \le\ 5-k \qquad \text{for every } W\in\tbinom{[n]}{4} \text{ such that } H[W] \text{ has a perfect matching.}$$
\end{lemma}

\begin{proof}
Let $e=v_1v_2$ and $f=v_3v_4$ be two disjoint edges of $H$, and let $S$ be the set of their common
neighbours in $J(n,2)$, that is, $S=\{v_1v_3,v_1v_4,v_2v_3,v_2v_4\}$
by~\eqref{eq:common-johnson}. Since $J(n,2)$ has diameter two for $n\ge 4$,
Lemma~\ref{lem:diam2} says that $X$ is a $k$-ftmv set if and only if $|S\setminus X|\ge k+1$ for
every such pair $e,f$. As $|S|=4$, this condition is equivalent to
\begin{equation}\label{eq:tri-cond}
|S\cap X|\ \le\ 4-(k+1)=3-k .
\end{equation}
Put $W=\{v_1,v_2,v_3,v_4\}$. The six pairs inside $W$ are $e$, $f$ and the four elements of $S$;
as $e,f\in X$ we get $e(H[W])=2+|S\cap X|$, so that~\eqref{eq:tri-cond} is equivalent to
$e(H[W])\le 5-k$.
Finally, the pairs of disjoint edges of $H$ spanning $W$ are exactly the perfect matchings of
$H[W]$, so ranging over all pairs of disjoint edges of $H$ is the same as ranging over all
$4$-subsets $W$ whose induced subgraph has a perfect matching.
\end{proof}

\begin{corollary}\label{cor:johnson-cases}
Let $n\ge 4$, $X\subseteq V(J(n,2))$ and $H=H_X$.
\begin{enumerate}
\item[(i)] For $0\le k\le2$, $X$ is a $k$-ftmv set if and only if
$e(H[W])\le5-k$ for every $W\in\binom{[n]}4$. Equivalently, $H$ is
$K_4$-free for $k=0$, $(K_4-e)$-free for $k=1$, and both $C_4$-free
and paw-free for $k=2$.
\item[(ii)] $X$ is a $3$-ftmv set if and only if $H$ is $P_4$-free.
\item[(iii)] For $k\ge4$, $X$ is a $k$-ftmv set if and only if $H$
has no two disjoint edges.
\end{enumerate}
\end{corollary}

\begin{proof}
(i) A violation of the edge bound uses at least four edges.
Any four edges on four vertices form either a cycle or a paw,
according as the two missing edges are disjoint or incident.
Both graphs contain a perfect matching. Thus every violation is
detected by Lemma~\ref{lem:johnson-master}, even without imposing
a matching hypothesis in (i). The minimal violations have six, five
and four edges at the three successive levels.

(ii) For $k=3$ a four-set inducing a perfect matching together with
any further edge violates Lemma~\ref{lem:johnson-master}.
Such an edge joins the two matching edges into a $P_4$. Conversely,
the end edges of any $P_4$ form a perfect matching on its four vertices.

(iii) For $k\ge4$ we have $5-k<2$, so no four-set may contain a
perfect matching. Equivalently, the edges of $H$ are pairwise
intersecting.
\end{proof}

For $k=1$ we shall need the Tur\'an number of $K_4-e$. Note that a graph contains no $K_4-e$ if and
only if no two of its triangles share an edge. The study of triangles sharing an edge in graphs
with more than $n^2/4$ edges goes back to Erd\H{o}s~\cite{erdos-1962}, and the following lemma is
known; see~\cite{yan-2025} and the references therein. For completeness we include a short
direct proof, valid for every $n\ge 4$.

\begin{lemma}\label{lem:diamond}
For every $n\ge 4$, $\ex(n;K_4-e)=\lfloor n^2/4\rfloor$.
\end{lemma}

\begin{proof}
The complete bipartite graph $K_{\lceil n/2\rceil,\lfloor n/2\rfloor}$ is triangle-free, hence
contains no $K_4-e$, and has $\lfloor n^2/4\rfloor$ edges. For the upper bound we use induction on
$n$. Let $H$ be a graph on $n\ge 4$ vertices containing no $K_4-e$. If $H$ is triangle-free, then
$e(H)\le\lfloor n^2/4\rfloor$ by Mantel's theorem, the case of triangles in Tur\'an's
theorem~\cite{turan-1941}. Otherwise let $T$ be the vertex set of a triangle of $H$. A vertex
outside $T$ has at most one neighbour in $T$, because two neighbours in $T$ would create a copy of
$K_4-e$. Hence
\begin{equation}\label{eq:diamond}
e(H)\ \le\ 3+(n-3)+e(H-T)\ =\ n+e(H-T).
\end{equation}
If $n\in\{4,5,6\}$, then $e(H-T)\le\binom{n-3}{2}\in\{0,1,3\}$ and~\eqref{eq:diamond} gives
$e(H)\le 4,6,9$, respectively, that is, $e(H)\le\lfloor n^2/4\rfloor$. If $n\ge 7$, then $H-T$ has
$n-3\ge 4$ vertices and contains no $K_4-e$, so by the induction hypothesis
$e(H-T)\le (n-3)^2/4$ and~\eqref{eq:diamond} gives
$$e(H)\ \le\ n+\frac{(n-3)^2}{4}\ =\ \frac{n^2}{4}-\frac{2n-9}{4}\ <\ \frac{n^2}{4};$$
since $e(H)$ is an integer, $e(H)\le\lfloor n^2/4\rfloor$.
\end{proof}

We can now determine $\mv{k}(J(n,2))$ for every $k$. Write
$$f(n)=\ex(n;\{C_3,C_4\})$$
for the maximum size of a graph on $n$ vertices of girth at least five, with $f(0)=0$.

\begin{theorem}\label{thm:johnson}
Let $n\ge 5$. Then
$$\mv{k}(J(n,2))=\left\{\begin{array}{ll}
\left\lfloor n^2/3\right\rfloor;                 & k=0,\\[2pt]
\left\lfloor n^2/4\right\rfloor;                 & k=1,\\[2pt]
f(n)=\ex(n;\{C_3,C_4\});                         & k=2,\\[2pt]
n;                                               & k=3 \text{ and } n\equiv 0 \pmod 3,\\[2pt]
n-1;                                             & k=3 \text{ and } n\not\equiv 0 \pmod 3,\\[2pt]
n-1;                                             & k\ge 4 .
\end{array}\right.$$
\end{theorem}

\begin{proof}
By Corollary~\ref{cor:johnson-cases}, in each case $\mv{k}(J(n,2))$ is the maximum size of an
$n$-vertex graph $H$ satisfying the stated property.

\smallskip
$\mathbf{k=0}$. 
We must compute $\ex(n;K_4)$. By Tur\'an's theorem~\cite{turan-1941} the unique
extremal graph is $T_3(n)$, and a direct computation gives $e(T_3(n))=\lfloor n^2/3\rfloor$. Indeed,
writing $n=3q+r$ with $r\in\{0,1,2\}$, the parts of $T_3(n)$ have sizes $q$ or $q+1$ and
$e(T_3(n))=\frac12\big(n^2-\sum_i n_i^2\big)$ equals $3q^2$, $3q^2+2q$, $3q^2+4q+1$ for $r=0,1,2$
respectively, which in all three cases equals $\lfloor n^2/3\rfloor$.

\smallskip
$\mathbf{k=1}$.
We must compute $\ex(n;K_4-e)$, which equals $\lfloor n^2/4\rfloor$ by Lemma~\ref{lem:diamond}.

\smallskip
$\mathbf{k=2}$.
By Corollary~\ref{cor:johnson-cases}(i), $H$ contains neither $C_4$ nor the paw.
Being paw-free means that no triangle of $H$ has an incident edge outside it, i.e.\ the vertex set of
every triangle of $H$ is a connected component isomorphic to $K_3$. Hence $H$ is the disjoint union
of $t\ge 0$ triangles and a graph $H'$ on $n-3t$ vertices which is triangle-free and $C_4$-free,
that is $\girth(H')\ge 5$. Therefore $e(H)\le 3t+f(n-3t)$, and we claim that
$3t+f(n-3t)\le f(n)$. Attaching a pendant vertex to a graph with at least one vertex creates no
cycle, so $f(m+1)\ge f(m)+1$ for every $m\ge 1$; hence, if $n-3t\ge 1$, then
$f(n)\ge f(n-3t)+3t$. If $n=3t$, the claim reads $n\le f(n)$, which holds because $n\ge 5$ and the
cycle $C_n$ has girth at least five. Conversely, an $n$-vertex graph of girth at least five contains
no $C_4$ and no triangle, hence no paw, so it is admissible and $\mv{2}(J(n,2))=f(n)$.

\smallskip
$\mathbf{k=3}$. We need $\ex(n;P_4)$. A cycle of length at least
four contains a $P_4$, and attaching an edge to a triangle also creates
one. Thus any component with a cycle is a triangle. A tree component
has diameter at most two and is a star, allowing a single vertex.
Consequently $n-e(H)$ counts the star components. This difference
can vanish precisely when $3\mid n$. Writing $n=3q+r$,
$0\le r\le2$, take $q$ triangles and, if $r>0$, one star on the
remaining $r$ vertices. This realizes both claimed optima.

\smallskip
$\mathbf{k\ge 4}$.
By Corollary~\ref{cor:johnson-cases}(iii), $H$ has at most one component containing an edge.
When present, this component is a star or a triangle. Thus
$e(H)\le\max\{n-1,3\}=n-1$ for $n\ge 4$, with equality for $H=K_{1,n-1}$. This agrees
with~\eqref{eq:omega-johnson} and~\eqref{eq:omega-lower}.
\end{proof}

\begin{remark}\label{rem:hierarchy}
For $k=2$, the extremal function in Theorem~\ref{thm:johnson} is
$f(n)=\ex(n;\{C_3,C_4\})$. In an $n$-vertex graph of girth at least five, adjacent vertices have
no common neighbour and non-adjacent vertices have at most one. Counting paths of length two
gives $\sum_v\binom{\deg(v)}2\le\binom n2-e(G)$, and hence $e(G)\le\frac12n\sqrt{n-1}$ by
Cauchy--Schwarz. Let $z(n,C_4)$ denote the Zarankiewicz number, that is,
the maximum number of edges in a $C_4$-free bipartite graph on $n$ vertices. Since bipartite graphs
are triangle-free, $f(n)\ge z(n,C_4)$. The classical estimate
$z(n,C_4)\sim (n/2)^{3/2}$ uses incidence graphs of projective planes
for the lower bound. Erd\H{o}s conjectured that $f(n)\sim z(n,C_4)$~\cite[(1.1)--(1.2) and Conjecture~1.1]{ma-yang-2025}.

In a recent preprint, Nagy~\cite[Theorem~1.3]{nagy-2026} disproved
this conjecture. Combining his bound with Theorem~\ref{thm:johnson} gives
\[
 \liminf_{n\to\infty}\frac{\mv{2}(J(n,2))}{z(n,C_4)}
 =\liminf_{n\to\infty}\frac{f(n)}{z(n,C_4)}
 \ge \rho,\qquad
 \rho=\frac{164}{175}\left(\frac{70}{67}\right)^{3/2}>1.000784.
\]
If $X$ is a $2$-ftmv set and $H_X$ is bipartite, then
Corollary~\ref{cor:johnson-cases}(i) implies that $H_X$ is $C_4$-free.
Hence $|X|=e(H_X)\le z(n,C_4)$, so restricting $H_X$ to bipartite
graphs precludes asymptotic optimality. The exact asymptotic behaviour
of $\mv{2}(J(n,2))$ remains open.
For exact values at small orders see~\cite{garnick-1993}.
\end{remark}

\begin{remark}\label{rem:known}
At $k=0$, Theorem~\ref{thm:johnson} recovers the equality
$\mu(J(n,2))=\ex(n;K_4)=\lfloor n^2/3\rfloor$ established
in~\cite[Theorem 3.2]{cicerone-2024b} and reproved by a
different method in~\cite[Theorem 6.4]{boruzanli-2024}. The cases
$k\ge1$ are new.
\end{remark}

\begin{remark}\label{rem:gp-johnson}
Since $J(n,2)$ is strongly regular with $c=4$, Corollary~\ref{cor:gp} gives
$\mv{3}(J(n,2))=\gp(J(n,2))$. Thus the case $k=3$ of Theorem~\ref{thm:johnson} determines the
general position number of $J(n,2)\cong L(K_n)$, $n\ge 5$: it is $n$ if $3\mid n$ and $n-1$
otherwise. This agrees with the value of $\gp(L(K_n))$ obtained in~\cite{ghorbani-2021} by a
direct argument. Moreover, by~\eqref{eq:gp} and~\eqref{eq:omega-johnson},
$k^{*}(J(n,2))=4$ if and only if $3\mid n$, which explains the two examples of
Remark~\ref{rem:kstar}.
\end{remark}

\begin{table}[H]
\centering
\begin{tabular}{c|c|ccccc}
\hline
$n$ & $\omega(J(n,2))$ & $k=0$ & $k=1$ & $k=2$ & $k=3$ & $k\ge 4$\\
\hline
$5$  & $4$ & $8$  & $6$  & $5$  & $4$ & $4$\\
$6$  & $5$ & $12$ & $9$  & $6$  & $6$ & $5$\\
$7$  & $6$ & $16$ & $12$ & $8$  & $6$ & $6$\\
$8$  & $7$ & $21$ & $16$ & $10$ & $7$ & $7$\\
$9$  & $8$ & $27$ & $20$ & $12$ & $9$ & $8$\\
$10$ & $9$  & $33$ & $25$ & $15$ & $9$  & $9$\\
$11$ & $10$ & $40$ & $30$ & $16$ & $10$ & $10$\\
\hline
\end{tabular}
\caption{The values of $\mv{k}(J(n,2))$ given by Theorem~\ref{thm:johnson}. The entries of the
column $k=2$ are the values of $f(n)$ tabulated in~\cite{garnick-1993} (for $n=10$ the extremal
graph is the Petersen graph). All the entries with $n\le 9$ have been confirmed by the two integer
programs of Section~\ref{sec:diam2}.}
\label{tab:johnson}
\end{table}

\subsection{Total, outer and dual mutual-visibility}\label{sec:johnson-variety}

Let $X\subseteq V(J(n,2))$ and write $H=H_X$.
In Lemma~\ref{lem:johnson-master} both edges of the matching belong
to $H$. For the other three variants we must also consider matchings
with one or both edges outside $H$. The choice of matchings
depends on the variant.

Fix a four-element set $W\subseteq[n]$ and write $F=E(H[W])$.
Each perfect matching $M=\{e,f\}$ of the \emph{complete} graph on
$W$ represents a nonedge of $J(n,2)$. Among the four common neighbours
of $e$ and $f$, exactly $|F\setminus M|$ belong to $X$.
Thus $p_X(e,f)=4-|F\setminus M|$, so $p_X(e,f)\ge k+1$ if and only if
\begin{equation}\label{eq:clear-johnson}
 |F\setminus M|\le3-k.
\end{equation}
Since $r_X(e,f)=|F\cap M|$, Definition~\ref{def:variety} immediately
gives the following criterion.

\begin{lemma}\label{lem:johnson-variety}
Let $n\ge4$, $k\ge0$, $X\subseteq V(J(n,2))$ and $H=H_X$.
For each variant below, $X$ is feasible if and only if, for every
$W\in\binom{[n]}4$ with $F=E(H[W])$, inequality~\eqref{eq:clear-johnson}
holds for all the indicated perfect matchings of $K_n[W]$.
\[
 \begin{array}{ll}
 \text{Total} & \text{all three perfect matchings of }K_n[W],\\
 \text{Outer} & \text{those meeting }F,\\
 \text{Dual} & \text{those contained in }F\text{ or disjoint from }F.
 \end{array}
\]
\end{lemma}

Thus the three problems amount to maximizing $e(H)$ subject to
restrictions on the induced subgraphs $H[W]$ of order four.
For the dual case at $k=0$, let $d(n)$ denote the maximum number of
edges in an $n$-vertex graph containing no $K_4$ and no induced $C_4$.

\begin{theorem}\label{thm:johnson-variety}
For $n\ge5$ and $k\ge0$, the total, outer and dual fault-tolerant mutual-visibility
numbers of $J(n,2)$ are given in the last three rows of Table~\ref{tab:johnson-variety}.
\end{theorem}

\begin{table}[H]
\centering
\begin{tabular}{c|ccccc}
\hline
$k$ & $0$ & $1$ & $2$ & $3$ & $\ge4$\\
\hline
$\mv{k}(J(n,2))$  & $\lfloor n^2/3\rfloor$ & $\lfloor n^2/4\rfloor$ & $\ex(n;\{C_3,C_4\})$ & $n$ or $n-1$ & $n-1$\\
$\mvt{k}(J(n,2))$ & $\ex(n;C_4)$ & $n$ or $n-1$ & $1$ & $0$ & ---\\
$\mvo{k}(J(n,2))$ & $\lfloor n^2/4\rfloor$ & $\lfloor n^2/4\rfloor$ & $\lfloor 2n/3\rfloor$ & $\lfloor n/2\rfloor$ & $0$\\
$\mvd{k}(J(n,2))$ & $d(n)$ & $\lfloor 3(n-1)/2\rfloor$ & $n-1$ & $n-1$ & ---\\
\hline
\end{tabular}
\caption{The four fault-tolerant mutual-visibility parameters of $J(n,2)$, $n\ge5$
(Theorems~\ref{thm:johnson} and~\ref{thm:johnson-variety}). ``$n$ or $n-1$'' means $n$ if $3\mid n$
and $n-1$ otherwise; ``---'' means that no such set exists.}
\label{tab:johnson-variety}
\end{table}

\begin{proof}
Write $H=H_X$. Fix $W\in\binom{[n]}4$ and let $F=E(H[W])$.
The three perfect matchings $M_1,M_2,M_3$ of $K_n[W]$
partition its six edges. Set $a_i=|F\cap M_i|$, indexing the matchings
so that $a_1\le a_2\le a_3$. Thus $|F|=a_1+a_2+a_3$.

For a given variant, $M_i$ is relevant precisely when $a_i\in R$
(Definition~\ref{def:variety}). Since $|F\setminus M_i|=|F|-a_i$,
\eqref{eq:clear-johnson} yields $k\le3-|F|+a_i$ for each such matching.
The smallest relevant $a_i$ gives the strongest bound. With the
convention $\min\emptyset=\infty$, the condition on $W$ becomes
\[
 k\le 3-|F|+\min\{a_i:a_i\in R\}.
\]
The array below gives this bound for all eleven graphs on four vertices.
Here $\infty$ means that no matching is relevant, and $-1$ excludes
the configuration even at $k=0$. The mutual case uses $R=\{2\}$.
\[
\begin{array}{l|c|rrrr}
 & &\multicolumn{4}{c}{\text{Local upper bound on }k}\\
 H[W] &(a_1,a_2,a_3)&\text{Mutual}&\text{Total}&\text{Outer}&\text{Dual}\\ \hline
 4K_1               &(0,0,0)&\infty&3&\infty&3\\
 K_2\cup 2K_1       &(0,0,1)&\infty&2&3&2\\
 P_3\cup K_1        &(0,1,1)&\infty&1&2&1\\
 2K_2               &(0,0,2)&3&1&3&1\\
 K_3\cup K_1,\ K_{1,3}&(1,1,1)&\infty&1&1&\infty\\
 P_4                &(0,1,2)&2&0&1&0\\
 \text{paw}         &(1,1,2)&1&0&0&1\\
 C_4                &(0,2,2)&1&-1&1&-1\\
 K_4-e              &(1,2,2)&0&-1&-1&0\\
 K_4                &(2,2,2)&-1&-1&-1&-1
\end{array}
\]
For $C_4$, the two diagonals form the matching with $a_i=0$.
This gives $3-4+0=-1$ in the total and dual variants. In the outer
variant only the matchings with $a_i=2$ count, giving $3-4+2=1$.

We now fix $k$ and use these local bounds to maximize $e(H)$,
obtaining the last three rows of Table~\ref{tab:johnson-variety}.

\smallskip\noindent
\textbf{Total.}
At $k=0$ the excluded induced graphs are $C_4$, $K_4-e$ and $K_4$,
precisely the graphs on four vertices containing a cycle of length
four. This gives $\ex(n;C_4)$~\cite[Theorem 3.7]{cicerone-2024b}.
At $k=1$ the paw and $P_4$ also disappear, so the forbidden ordinary
subgraph is $P_4$. Its extremal number was computed in
Theorem~\ref{thm:johnson}. At $k=2$ every four vertices span at most
one edge. Since any two edges fit into a four-element set, one edge
is optimal. At $k=3$ only the empty graph remains, and for $k\ge4$
no row is admissible.

\smallskip\noindent
\textbf{Outer.}
At $k=0$ one must avoid a diamond as an ordinary subgraph
\cite[Theorem 3.9]{cicerone-2024b}, giving $\lfloor n^2/4\rfloor$
by Lemma~\ref{lem:diamond}. At $k=1$ the forbidden induced graphs
are the paw, the diamond and $K_4$. These are exactly the ways to
attach a fourth vertex to a triangle by at least one edge. Thus each
triangle is a component. If there are $t$ triangles, Mantel's theorem
on the remaining vertices yields
\[
 e(H)\le3t+\lfloor(n-3t)^2/4\rfloor\le\lfloor n^2/4\rfloor,
\]
where the second inequality follows from $3t(2n-3t-4)\ge0$.
The balanced complete bipartite graph attains the bound.

At $k=2$ at most two edges may occur on any four vertices.
This excludes degree three or more, a triangle and a $P_4$.
Consequently every component is a path on at most three vertices,
and any disjoint union of such paths satisfies the condition.
A component of order $m\le3$ has $m-1\le 2m/3$ edges. Taking
$\lfloor n/3\rfloor$ copies of $P_3$ and adding an edge if two
vertices remain attains $\lfloor2n/3\rfloor$.
At $k=3$ the edges must form a matching, with maximum size $\lfloor n/2\rfloor$.
For $k\ge4$ only the empty graph is admissible.

\smallskip\noindent
\textbf{Dual.}
At $k=0$ the table gives exactly the restrictions defining $d(n)$,
as in~\cite[Theorem 3.12]{cicerone-2024b}. At $k=1$ the forbidden
induced graphs are $P_4,C_4,K_4-e,K_4$. The first two exclusions
make $H$ trivially perfect. Hence every connected component $C$ has
a universal vertex $v$~\cite{golumbic-1978}. Two incident edges in
$C-v$ would, with $v$, induce a diamond or a $K_4$. Thus $C-v$ is
a matching with possible isolated vertices. Conversely, in a component
of this form four vertices missing $v$ span at most a matching, and
four containing $v$ induce a star or a paw. A four-set meeting several
components induces a disconnected graph, so all four exclusions hold.
Writing $m=|V(C)|$, we obtain
\[
 e(C)\le m-1+\lfloor(m-1)/2\rfloor=\lfloor3(m-1)/2\rfloor.
\]
Summing over components gives at most $\lfloor3(n-1)/2\rfloor$ edges.
One universal vertex joined to a maximum matching on the remaining
$n-1$ vertices, including its unmatched vertex if any, attains the bound.

At $k=2$ no allowed row contains two disjoint edges. Thus all edges
lie in a star or a triangle, giving at most $n-1$ edges. A spanning
star induces only $4K_1$ and $K_{1,3}$, both allowed even at $k=3$.
This proves the optimum at both levels. More precisely, a star with
at least two edges must span, since an isolated vertex together with
its centre and two leaves would induce $P_3\cup K_1$. For $k=3$ a
single edge or a triangle with isolated vertices also fails, since
$n\ge5$ allows us to select two endpoints and two isolated vertices.

Finally, for $k\ge4$ Proposition~\ref{prop:dual-exist} applies because
$\kg(J(n,2))=4$. The complement $K(n,2)$ contains the odd cycle
\[
 \{1,2\},\ \{3,4\},\ \{1,5\},\ \{2,3\},\ \{4,5\},\ \{1,2\}.
\]
It cannot be bipartite, so $\mvd{k}(J(n,2))$ is undefined.
\end{proof}

The two integer programs described in Section~\ref{sec:diam2} independently confirmed
all 100 instances covered by Table~\ref{tab:johnson-variety} for $5\le n\le9$ and $0\le k\le4$,
including the cases of non-existence.

\begin{remark}\label{rem:dn}
The first column of Table~\ref{tab:johnson-variety} corresponds to $k=0$.
For $J(n,2)\cong L(K_n)$ the
parameters $\mu$, $\mu_t$, $\mu_o$ and $\mu_d$ were reduced to $\ex(n;K_4)$, $\ex(n;C_4)$,
$\ex(n;K_4-e)$ and $d(n)$ in~\cite[Theorems 3.2, 3.7, 3.9 and 3.12]{cicerone-2024b}; see
also~\cite[Theorems 6.2 and 6.4]{boruzanli-2024} for $\mu_t$ and $\mu$. The value
$\ex(n;K_4-e)=\lfloor n^2/4\rfloor$ was derived there for $n$ large enough from a general theorem on
graphs with a colour-critical edge~\cite[Corollary 3.11]{cicerone-2024b}, and
Lemma~\ref{lem:diamond} shows that it holds for every $n\ge 4$. The columns with $k\ge 1$ are new.

Three entries involve extremal functions for which no general closed form is known:
$f(n)$ (Remark~\ref{rem:hierarchy}), $\ex(n;C_4)$ and $d(n)$. For $5\le n\le10$, the values of
$d(n)$ are $7,10,12,15,18,21$, respectively~\cite{cicerone-2024b}, as confirmed by our
computations. The corresponding values of $\ex(n;C_4)$ are $6,7,9,11,13,16$.
Every $C_4$-free graph is admissible for $d(n)$, so
$d(n)\ge\ex(n;C_4)=(\frac12+o(1))n^{3/2}$~\cite{erdos-1966}.
An elementary upper estimate follows from Gy\'arf\'as, Hubenko and Solymosi~\cite{gyarfas-2002}:
an induced-$C_4$-free graph of average degree $a$ has a clique of order at least $a^2/(10n)$.
With clique number at most three this gives $d(n)\le\sqrt{7.5}\,n^{3/2}$.
Asymptotically, Illingworth's bound for $H$-free, induced-$K_{2,t}$-free graphs gives
$d(n)\le(1/\sqrt2+o(1))n^{3/2}$~\cite[Theorem 18]{illingworth-2021}. Indeed, take $H=K_4$ and
$t=2$. Deleting one vertex of $H$ leaves $K_3$, and $H$ has no non-adjacent pair to delete, so
the Ramsey number in the bound is $R(K_2,K_3)=3$. The asymptotic leading coefficient of $d(n)$
remains undetermined.
\end{remark}

For $k\ge4$, the zero and the dashes in Table~\ref{tab:johnson-variety} have distinct meanings.
The empty set is the only feasible outer set, whereas even the empty set fails the total and
dual conditions and neither variant has a feasible set.

%%%%%%%%%%%%%%%%%%%%%%%%%%%%%%%%%%%%%%%%%%
\section{Kneser graphs \texorpdfstring{$K(n,\ell)$}{K(n,l)}}\label{sec:kneser}
%%%%%%%%%%%%%%%%%%%%%%%%%%%%%%%%%%%%%%%%%%

Let $\ell\ge2$ and $n\ge2\ell+1$. The Kneser graph $K(n,\ell)$ has vertex set $\binom{[n]}{\ell}$,
two vertices being adjacent if and only if they are disjoint; thus $K(n,2)=\overline{J(n,2)}$. A
clique of $K(n,\ell)$ is a family of pairwise disjoint $\ell$-sets, and therefore
\begin{equation}\label{eq:omega-kneser}
\omega(K(n,\ell))=\left\lfloor n/\ell \right\rfloor .
\end{equation}
By a result of Valencia-Pabon and Vera~\cite{valencia-2005},
$\diam(K(n,\ell))=\lceil (\ell-1)/(n-2\ell)\rceil+1$, so that
\begin{equation}\label{eq:kneser-diam}
\diam(K(n,\ell))=2 \quad\Longleftrightarrow\quad n\ge 3\ell-1 .
\end{equation}
Throughout this section we assume $n\ge3\ell-1$, so that Lemma~\ref{lem:diam2} applies. Two
distinct vertices $A,B$ of $K(n,\ell)$ are non-adjacent exactly when they intersect, and then their
common neighbours are the $\ell$-subsets of $[n]\setminus(A\cup B)$:
\begin{equation}\label{eq:common-kneser}
N(A)\cap N(B)=\tbinom{[n]\setminus(A\cup B)}{\ell},\qquad
|N(A)\cap N(B)|=\tbinom{n-2\ell+i}{\ell},\ \ i=|A\cap B|\in[\ell-1].
\end{equation}
The co-degree is thus largest when $|A\cap B|=\ell-1$ and smallest when $|A\cap B|=1$, and
Corollary~\ref{cor:diam2-kg} gives
\begin{equation}\label{eq:kneser-kg}
\kg(K(n,\ell))=\tbinom{n-\ell-1}{\ell}, \qquad \kgm(K(n,\ell))=\tbinom{n-2\ell+1}{\ell}.
\end{equation}
For $\ell=2$ both values equal $\binom{n-3}{2}$, in accordance with~\eqref{eq:srg-kneser}.

\begin{theorem}\label{thm:kneser-threshold}
Let $\ell\ge2$ and $n\ge3\ell-1$. Then $k^{*}(K(n,\ell))=\binom{n-\ell-1}{\ell}$. More precisely,
$\mv{k}(K(n,\ell))=\lfloor n/\ell\rfloor$ for every $k\ge\binom{n-\ell-1}{\ell}$, while
$\mv{k}(K(n,\ell))\ge n-\ell+1>\lfloor n/\ell\rfloor$ for every $k<\binom{n-\ell-1}{\ell}$.
\end{theorem}

\begin{proof}
Put $b=\binom{n-\ell-1}{\ell}$, and note that $b\ge 1$ because $n-\ell-1\ge\ell$.
By~\eqref{eq:kneser-kg} and Corollary~\ref{cor:diam2-kg}, $\mv{k}(K(n,\ell))=\omega(K(n,\ell))$
for $k\ge b$, and~\eqref{eq:omega-kneser} gives the value. For the second assertion, fix an
$(\ell-1)$-subset $D$ of $[n]$ and let $X=\{D\cup\{x\}:\ x\in[n]\setminus D\}$, so that
$|X|=n-\ell+1$. Two distinct members $A,B$ of $X$ intersect exactly in $D$; hence they are
non-adjacent and, by~\eqref{eq:common-kneser}, they have exactly $b$ common neighbours, namely the
$\ell$-subsets of $[n]\setminus(A\cup B)$. None of these belongs to $X$, since every member of $X$
contains the non-empty set $D$. By Lemma~\ref{lem:diam2}, $X$ is a $(b-1)$-ftmv set, hence a
$k$-ftmv set for every $k\le b-1$. Finally, $n-\ell+1>n/\ell$ is equivalent to $n>\ell$.
\end{proof}

The construction extends to fixed sets of other sizes. For $1\le i\le\ell-1$, the
$\ell$-sets containing a fixed $i$-set form a set of $\binom{n-i}{\ell-i}$ vertices in which any
two non-adjacent vertices have at least $\binom{n-2\ell+i}{\ell}$ common neighbours, none of them
in the set. Hence, by Lemma~\ref{lem:diam2},
\begin{equation}\label{eq:kneser-sunflower}
\mv{k}(K(n,\ell))\ \ge\ \tbinom{n-i}{\ell-i} \qquad\text{for every } k<\tbinom{n-2\ell+i}{\ell},
\quad 1\le i\le \ell-1 .
\end{equation}

\subsection{Total mutual-visibility and covering designs}\label{sec:kneser-total}

For integers $v\ge\kappa\ge t\ge1$ and $\lambda\ge1$, a
\emph{$\lambda$-fold $(v,\kappa,t)$-covering} is a family
$\mathcal B\subseteq\binom{[v]}{\kappa}$ of distinct subsets, called
\emph{blocks}, such that each $t$-subset of $[v]$ is contained in at
least $\lambda$ blocks. When such a covering exists, its minimum
cardinality is denoted by $C_\lambda(v,\kappa,t)$. We write
$C(v,\kappa,t)=C_1(v,\kappa,t)$~\cite{gordon-2006}.

The requirement that blocks be distinct is essential here. For two
intersecting vertices $A,B$ of $K(n,\ell)$, a vertex $W$ outside $X$
is a common neighbour exactly when $A\cup B\subseteq[n]\setminus W$.
Counting the block $[n]\setminus W$ twice would count the same
geodesic twice. In particular, covering numbers defined by allowing
repeated blocks need not give the desired parameter.

\begin{theorem}\label{thm:kneser-total}
Let $\ell\ge2$ and $n\ge3\ell-1$. The total problem on $K(n,\ell)$
is feasible exactly for $k<\binom{n-2\ell+1}{\ell}$. In this range,
\[
 \mvt{k}(K(n,\ell))=\binom n\ell-C_{k+1}(n,n-\ell,2\ell-1).
\]
\end{theorem}

\begin{proof}
The feasibility range follows from~\eqref{eq:kgm}
and~\eqref{eq:kneser-kg}. For $X\subseteq V(K(n,\ell))$, put
$S=\binom{[n]}\ell\setminus X$ and
$\mathcal B=\{[n]\setminus W:W\in S\}$. By~\eqref{eq:common-kneser}
and Lemma~\ref{lem:diam2}, the number of unselected common neighbours
of distinct intersecting $A,B$ equals the number of blocks containing
$A\cup B$.
Among all such unions it suffices to test those of size $2\ell-1$.
Indeed, each smaller union extends to a set of that size, and every
block containing the extension covers the original union. Conversely,
given $T$ of size $2\ell-1$, choose one point of $T$ and partition the
others into two groups of size $\ell-1$. Adding the chosen point to
each group realizes $T$ as a union of the required kind.

Hence the total condition is equivalent to
\begin{equation}\label{eq:kneser-total-cond}
 |\{W\in S: W\cap T=\emptyset\}|\ge k+1
 \qquad\text{for all }T\in\tbinom{[n]}{2\ell-1}.
\end{equation}
The left-hand side counts the blocks of $\mathcal B$ containing $T$.
Complementation is a bijection from the family of omitted $\ell$-sets
to the family of blocks. Conversely, every such covering determines a
feasible set $X$ by omitting exactly the complements of its blocks.
Maximizing $|X|=\binom n\ell-|\mathcal B|$ gives the formula.
\end{proof}

At $k=0$ we recover the covering formula of Boruzanl\i{} Ekinci and
Bujt\'as~\cite[Theorem 3.2]{boruzanli-2024} in the diameter-two range.
The next result pinpoints when the smallest possible family of omitted
vertices can be realized by disjoint $\ell$-sets.

\begin{theorem}\label{thm:kneser-covering}
Let $\ell\ge2$ and $\lambda\ge1$. Whenever a $\lambda$-fold $(n,n-\ell,2\ell-1)$-covering exists,
$$C_\lambda(n,n-\ell,2\ell-1)\ \ge\ 2\ell+\lambda-1,$$
with equality if and only if $n\ge\ell(2\ell+\lambda-1)$. Consequently, for every $k\ge0$,
$$\mvt{k}(K(n,\ell))=\binom{n}{\ell}-2\ell-k \qquad\text{for every } n\ge\ell(2\ell+k),$$
while $\mvt{k}(K(n,\ell))<\binom{n}{\ell}-2\ell-k$ whenever $3\ell-1\le n<\ell(2\ell+k)$ and
$\mvt{k}(K(n,\ell))$ is defined.
\end{theorem}

\begin{proof}
Set $t=2\ell-1$ and take complements of the blocks. The resulting
family $S$ of $s$ distinct $\ell$-sets satisfies
\[
 |\{W\in S: W\cap T\ne\emptyset\}|\le s-\lambda
                 \qquad(T\in\tbinom{[n]}t).
\]
Some $T$ meets at least $\min\{s,t\}$ members. To see this, choose a
point from each of that many members and extend the set of chosen
points to size $t$. As $\lambda\ge1$, we obtain $s>t$ and
$s\ge t+\lambda$.

Equality allows a $t$-set to meet at most $t$ members. If two members
share a point, take that point and one point from each of $t-1$ other
members. There are enough members since $s=t+\lambda\ge t+1$.
Extending to size $t$ now gives a set meeting at least $t+1$ members,
a contradiction. Thus equality forces disjointness and requires
$n\ge\ell(t+\lambda)$. Conversely, at this order or above one can
choose $t+\lambda$ disjoint $\ell$-sets. Any $t$ points meet at most
$t$ of them, so their complements give the desired covering.

With $\lambda=k+1$, this construction also proves feasibility whenever
$n\ge\ell(2\ell+k)$. The two conclusions about $\mvt{k}$ now follow
from Theorem~\ref{thm:kneser-total}.
\end{proof}

For $k=0$, Theorem~\ref{thm:kneser-covering} gives $\mu_t(K(n,\ell))=\binom{n}{\ell}-2\ell$ for
$n\ge2\ell^2$, recovering~\cite[Theorem 3.2]{boruzanli-2024}. At fixed $n$ and $\ell$, increasing
$k$ to $k+1$ reduces the total number by one whenever $n\ge\ell(2\ell+k+1)$, so that both levels
lie in the range of the formula.

\subsection{The four parameters for large \texorpdfstring{$n$}{n}}\label{sec:kneser-main}

For total mutual-visibility,~\eqref{eq:kneser-total-cond} applies
to every $(2\ell-1)$-set. To obtain an upper bound on $\mv{k}$,
we need a violation on a set realized as the union of two \emph{selected}
vertices. The following argument supplies such a pair whenever too few
vertices have been omitted, extending the result for $k=0$
in~\cite{boruzanli-2024}.

\begin{theorem}\label{thm:kneser-main}
Let $\ell\ge2$ and $k\ge0$.
\begin{enumerate}
\item[(i)] If $n\ge\ell(2\ell+k-1)$, then $\mv{k}(K(n,\ell))\le\binom{n}{\ell}-2\ell-k$.
\item[(ii)] If $n\ge\ell(2\ell+k)$, then
$$\mv{k}(K(n,\ell))=\mvd{k}(K(n,\ell))=\mvo{k}(K(n,\ell))=\mvt{k}(K(n,\ell))=\binom{n}{\ell}-2\ell-k .$$
\end{enumerate}
\end{theorem}

\begin{proof}
Note that $n\ge\ell(2\ell+k-1)$ implies $n\ge\ell(2\ell-1)\ge3\ell-1$, so that $K(n,\ell)$ has
diameter two. Part (ii) follows from (i): by Theorem~\ref{thm:kneser-covering},
$\mvt{k}(K(n,\ell))=\binom{n}{\ell}-2\ell-k$ for $n\ge\ell(2\ell+k)$, by~\eqref{eq:variety-order}
the dual and the outer parameters lie between the total and the mutual one, and (i) bounds the
latter by the same value.

For (i), put $t=2\ell-1$ and $s=t+k$. Suppose a $k$-ftmv set $X$
omits at most $s$ vertices. By~\eqref{eq:hereditary} we may shrink $X$
until its complement $S$ has exactly $s$ members. We claim that
some $t$-set $T\subseteq[n]$ and $z\in T$ satisfy
\begin{equation}\label{eq:kneser-claim}
T \text{ meets at least } t \text{ members of } S, \text{ and no member of } S
\text{ contained in } T \text{ contains } z .
\end{equation}
Assume the claim, split $T\setminus\{z\}$ into two sets $U,V$ of size $\ell-1$, and let
$A=U\cup\{z\}$ and $B=V\cup\{z\}$. These are two distinct $\ell$-subsets of $T$ containing $z$,
so they do not belong to $S$, that is, $A,B\in X$; moreover $A\cap B=\{z\}$ and $A\cup B=T$, so $A$
and $B$ are non-adjacent and, by~\eqref{eq:common-kneser}, their common neighbours are the
$\ell$-subsets of $[n]\setminus T$. At most $s-t=k$ of these belong to $S$, i.e.\ lie outside $X$,
which contradicts Lemma~\ref{lem:diam2}.

To prove the claim, first suppose two members of $S$ share a point
$x$. Their overlap gives $|\bigcup S|\le\ell s-1<n$.
Choose $z$ outside $\bigcup S$. With $x$ and one point from each of
$t-2$ further members we meet at least $t$ members using at most $t-1$
points. Include $z$ and complete the resulting set to size $t$.
This gives~\eqref{eq:kneser-claim}.

If the members of $S$ are disjoint, form $T$ by taking one point
from each of $t$ members. As $\ell\ge2$, none is contained in $T$.
Any $z\in T$ works.
\end{proof}

For $k=0$, part (ii) of Theorem~\ref{thm:kneser-main} is contained
in~\cite[Theorem 4.1 and Proposition 7.4]{boruzanli-2024}, where the equality
$\mu(K(n,\ell))=\mu_t(K(n,\ell))$ is in fact proved for all $n\ge 7\ell-5$. By
Theorem~\ref{thm:kneser-covering}, the range $n\ge\ell(2\ell+k)$ in (ii) is best possible as far as
the total parameter is concerned. Whether the four parameters still coincide below this range is a
different question, which we now examine for $\ell=2$.

\subsection{The case \texorpdfstring{$\ell=2$}{l=2}}\label{sec:kneser-two}

Return to the graph $H=H_X$ of Definition~\ref{def:HX}.
In $K(n,2)$ a nonedge consists of two incident edges of $K_n$.
Their three endpoints determine the common neighbourhood, so each
of the four conditions can be expressed in terms of triples.

\begin{lemma}\label{lem:kneser-master}
Let $n\ge5$, $k\ge0$ and $X\subseteq V(K(n,2))$, and put $H=H_X$.
For a triple $T\in\binom{[n]}3$ consider the inequality
\begin{equation}\label{eq:kneser-triple}
 \left|\tbinom{[n]\setminus T}{2}\setminus E(H)\right|\ge k+1
 \qquad\bigl(T\in\tbinom{[n]}3\bigr).
\end{equation}
For each of the four variants, $X$ is feasible if and only if
\eqref{eq:kneser-triple} holds for every triple $T$ specified below.
\[
 \begin{array}{ll}
 \text{Mutual} & e(H[T])\ge2,\\
 \text{Outer} & e(H[T])\ge1,\\
 \text{Total and dual} & \text{all triples}.
 \end{array}
\]
In particular $\mvd{k}(K(n,2))=\mvt{k}(K(n,2))$ whenever defined,
and both exist precisely for $k<\binom{n-3}{2}$.
\end{lemma}

\begin{proof}
Any two of the three pairs in $T$ have union $T$. By
\eqref{eq:common-kneser} and Lemma~\ref{lem:diam2}, their available
geodesics are counted by the left side of~\eqref{eq:kneser-triple}.
For mutual-visibility, $T$ must contain two selected pairs to impose
this inequality. For outer mutual-visibility, one selected pair suffices.
The total condition applies to every triple. To see why the dual
condition does as well, colour the three pairs by membership in $X$.
Two have the same colour, and their union is $T$. The feasibility
range follows from~\eqref{eq:kgm} and~\eqref{eq:kneser-kg}.
\end{proof}

For $\ell=2$ Theorem~\ref{thm:kneser-main} reads as follows.

\begin{corollary}\label{cor:kneser-two}
Let $k\ge0$. If $n\ge2k+8$, then
$$\mv{k}(K(n,2))=\mvd{k}(K(n,2))=\mvo{k}(K(n,2))=\mvt{k}(K(n,2))=\binom{n}{2}-k-4 ,$$
and if $n\ge 2k+6$, then $\mv{k}(K(n,2))\le\binom{n}{2}-k-4$.
\end{corollary}

For $k=0$ the first part of Corollary~\ref{cor:kneser-two}
is~\cite[Proposition 7.4]{boruzanli-2024}. For small $n$ the following constructions are of
interest; the second one is the case $\ell=2$ of~\eqref{eq:kneser-sunflower}.

\begin{proposition}\label{prop:kneser-constructions}
Let $n\ge 5$ and $k\ge 0$.
\begin{enumerate}
\item[(i)] If $3\le m\le n$ satisfies $\binom{n-3}{2}-\binom{m-3}{2}\ge k+1$, then
$\mv{k}(K(n,2))\ge\binom{m}{2}$.
\item[(ii)] If $\binom{n-3}{2}\ge k+1$, then $\mv{k}(K(n,2))\ge n-1$.
\end{enumerate}
\end{proposition}

\begin{proof}
(i) Take $X=\binom{[m]}2$, so $H$ consists of a clique on $[m]$ and
$n-m$ isolated vertices. If
$T\in\binom{[n]}{3}$ satisfies $e(H[T])\ge2$ then $T\subseteq[m]$. The edges of $H$ contained in
$[n]\setminus T$ are exactly the pairs inside $[m]\setminus T$, and there are $\binom{m-3}{2}$ of
them; hence the number of non-edges of $H$ inside $[n]\setminus T$ is
$\binom{n-3}{2}-\binom{m-3}{2}\ge k+1$. Lemma~\ref{lem:kneser-master} applies.

(ii) Let $H=K_{1,n-1}$ be the star centred at a vertex $v$, so $|X|=n-1$. If $T\in\binom{[n]}{3}$
satisfies $e(H[T])\ge 2$ then $v\in T$. Every edge of $H$ contains $v$, hence no edge of $H$ is
contained in $[n]\setminus T$, and the number of non-edges of $H$ inside $[n]\setminus T$ is
$\binom{n-3}{2}\ge k+1$. Lemma~\ref{lem:kneser-master} applies.
\end{proof}

For $n\ge7$, construction~(ii) is optimal at the last fault level below the stabilization threshold.
Indeed, by~\eqref{eq:srg-kneser} the graph $K(n,2)$ is strongly regular with $c=\binom{n-3}{2}$,
so that Corollary~\ref{cor:gp} gives $\mv{c-1}(K(n,2))=\gp(K(n,2))$, and the general position
number of $K(n,2)$ is $6$ for $n\in\{5,6\}$ and $n-1$ for $n\ge 7$~\cite{ghorbani-2021}. Hence
\begin{equation}\label{eq:kneser-last}
\mv{k}(K(n,2))=n-1 \qquad\text{for } k=\tbinom{n-3}{2}-1 \text{ and } n\ge 7.
\end{equation}
For $n=5$ (with $k=0$) and $n=6$ (with $k=2$), construction~(i) with $m=4$ attains the
optimum of $6$, in agreement with Table~\ref{tab:kneser}.

\begin{table}[H]
\centering
\begin{tabular}{c|cccc}
\hline
$n$ & $k=0$ & $k=1$ & $k=2$ & $k=3$\\
\hline
$5$  & $6\,/\,0$   & $2\,/\,$---  & $2\,/\,$---  & $2\,/\,$---\\
$6$  & $10\,/\,9$  & $10\,/\,3$   & $6\,/\,0$    & $3\,/\,$---\\
$7$  & $16\,/\,16$ & $15\,/\,12$  & $15\,/\,8$   & $11\,/\,4$\\
$8$  & $\mathbf{24}$ & $21\,/\,21$ & $21\,/\,18$ & $21\,/\,16$\\
$9$  & $\mathbf{32}$ & $30\,/\,30$ & $28\,/\,27$ & $28\,/\,25$\\
$10$ & $\mathbf{41}$ & $\mathbf{40}$ & $37\,/\,37$ & $36\,/\,35$\\
$11$ & $\mathbf{51}$ & $\mathbf{50}$ & $48\,/\,48$ & $45\,/\,45$\\
$12$ & $\mathbf{62}$ & $\mathbf{61}$ & $\mathbf{60}$ & $57\,/\,57$\\
$13$ & $\mathbf{74}$ & $\mathbf{73}$ & $\mathbf{72}$ & $70\,/\,70$\\
\hline
\end{tabular}
\caption{The values $\mv{k}(K(n,2))\,/\,\mvt{k}(K(n,2))$ for $5\le n\le13$ and $0\le k\le3$;
recall that $\mvd{k}(K(n,2))=\mvt{k}(K(n,2))$ by Lemma~\ref{lem:kneser-master}. A single boldface
entry marks the range $n\ge2k+8$ of Corollary~\ref{cor:kneser-two}, where all four parameters are
equal to $\binom{n}{2}-k-4$; ``---'' means that no $k$-fttmv set exists, which happens for
$k\ge\binom{n-3}{2}$. For $n=7$ the remaining values are $\mv{k}(K(7,2))=10,6,3$ for
$k=4$, $k=5$ and $k\ge6$, and $\mvt{k}(K(7,2))=1,0$ for $k=4,5$.}
\label{tab:kneser}
\end{table}

The computations in Table~\ref{tab:kneser} use the first integer
program of Section~\ref{sec:diam2}. At $k=0$ the mutual and total
parameters agree for $n=7$ but differ for $n=6$, where they are $10$ and
$9$. The three conditions on triples give different values at $(n,k)=(7,2)$,
namely $\mv{2}=15$, $\mvo{2}=11$ and $\mvd{2}=\mvt{2}=8$.

The expression $\binom{n}{2}-k-4$ may give the correct mutual number even below the range of
Corollary~\ref{cor:kneser-two}. For $n=k+5$ it equals $\binom{n-1}{2}$, the lower bound in
Proposition~\ref{prop:kneser-constructions}(i) with $m=n-1$. This construction is optimal for
$(n,k)\in\{(5,0),(6,1),(7,2),(8,3)\}$.

The column $k=0$ contains the values of $\mu(K(n,2))$ that are not covered
by~\cite{boruzanli-2024}, where $\mu(K(n,2))=\binom{n}{2}-4$ is proved for $n\ge 8$ and only the
lower bound $\mu(K(n,2))\ge n-1$ is given for $5\le n\le 7$~\cite[Proposition 4.2]{boruzanli-2024}:
$$\mu(K(5,2))=6,\qquad \mu(K(6,2))=10,\qquad \mu(K(7,2))=16,$$
where $K(5,2)$ is the Petersen graph. The value $6$ also follows
from~\cite[Section 5]{cera-2025}, since on a graph of diameter two the $2$-distance
mutual-visibility number equals $\mu$. The constructions of Proposition~\ref{prop:kneser-constructions}
are optimal for $n\le6$ and every $k<\binom{n-3}{2}$. For $n=7$ they give $15$ instead of $16$
at $k=0$ and $10$ instead of $11$ at $k=3$.

For $k\ge1$, Table~\ref{tab:kneser} suggests that equality among the parameters persists
at the two orders immediately below the range of Corollary~\ref{cor:kneser-two}.
The following theorem determines their values at both orders.

\begin{theorem}\label{thm:kneser-frontier}
Let $k\ge1$, $n\ge2k+6$ and $N=\binom n2$. The four parameters
$\mv{k}$, $\mvt{k}$, $\mvo{k}$ and $\mvd{k}$ of $K(n,2)$ have common value
\[
\begin{cases}
N-k-6 & \text{if } n=2k+6,\\
N-k-5 & \text{if } n=2k+7,\\
N-k-4 & \text{if } n\ge2k+8.
\end{cases}
\]
\end{theorem}

\begin{proof}
Corollary~\ref{cor:kneser-two} gives the last case. For the other two,
we prove a lower bound for $\mvt{k}$ and a matching upper bound for
$\mv{k}$. By~\eqref{eq:variety-order}, this will determine all four
parameters. Let $F$ be the graph on
$[n]$ whose edges are the omitted pairs, so $X=\binom{[n]}2\setminus E(F)$.
By Lemma~\ref{lem:kneser-master}, the total condition requires at least $k+1$ edges of $F$
disjoint from each triple $T$. The mutual condition requires this only when $e(F[T])\le1$.

\smallskip\noindent
\textbf{Lower bounds.}
For $n=2k+6$, take $F$ to be the disjoint union of two triangles and $k$ single edges.
Any triple meets at most five of its $k+6$ edges. Indeed, three vertices in distinct
components meet at most two edges in each triangle and one in a single-edge component.
Two vertices in the same component meet at most three edges there, and the third vertex
meets at most two more. For $n=2k+7$, take one triangle and $k+2$ single edges.
A triple meeting the triangle in zero, one, two or three vertices meets at most three,
four, four or three edges, respectively. At least $k+1$ edges remain disjoint from the
triple in both constructions. This gives the claimed lower bounds for the total parameter.

\begin{samepage}
\smallskip\noindent
\textbf{Reduction to the omitted-edge problem.}
Put $s=k+5$ when $n=2k+6$ and $s=k+4$ when $n=2k+7$.
In either case the construction above omits $s+1$ pairs.
If a $k$-ftmv set were larger, it would omit at most $s$ pairs.
By~\eqref{eq:hereditary} we could then remove selected pairs until
exactly $s$ were omitted. It therefore suffices to rule out a graph
$F$ with $s$ edges satisfying the mutual condition. We use strong
induction on $k$ for each of the two orders.\par
\end{samepage}

\smallskip\noindent
\textbf{Base cases.}
For $k=1,2,3$ the complete enumeration gives
\[
\begin{array}{c|rrrrrr}
 k & 1&1&2&2&3&3\\
 n & 8&9&10&11&12&13\\
 s & 6&5&7&6&8&7\\ \hline
 \text{non-isomorphic graphs }F &56&25&165&67&485&176\\
 \text{feasible complements }X &0&0&0&0&0&0
\end{array}
\]
For each column, \texttt{geng} from nauty~\cite{nauty} generates all graphs on $n$ vertices
with exactly $s$ edges up to isomorphism, including graphs with isolated vertices.
For each graph the accompanying script \texttt{verify\_kneser\_bases.py} tests all triples
$T$ with $e(F[T])\le1$ and rejects the graph as soon as fewer than $k+1$ edges are disjoint
from $T$. This property is invariant under relabelling, so the enumeration proves the six
base cases.

\smallskip\noindent
\textbf{Inductive step.}
Let $k\ge4$ and suppose that $F$ has $s$ edges and that $X$ is feasible.
To reduce $k$ to $k-d$ within the same family, we must decrease
the order by $2d$ and the number of edges by $d$. We show that
this is possible for some $1\le d<k$.

In both families $s\ge8$, $n\ge2s-4$ and $n>3s/2$.
Indeed, for $n=2k+6$ we have $n=2s-4$ and $s\ge9$, while
for $n=2k+7$ we have $n=2s-1$.

If a component is a single edge, delete its endpoints and take $d=1$.
If there is a leaf and no single-edge component, there must be an isolated vertex.
Otherwise each component has $e\ge2$ edges and at most $e+1\le3e/2$ vertices,
contrary to $n>3s/2$. Delete the leaf and an isolated vertex, again taking $d=1$.

It remains to consider graphs with no leaves. Let $d\ge2$ be the least positive degree
and $p$ the number of vertices of positive degree. Then $p\ge d+1$ and $pd\le2s$.
In particular $d(d+1)/2\le s\le k+5<k(k+1)/2$, so $d<k$.
The number of isolated vertices satisfies
\[
 n-p\ge 2s-4-2s/d.
\]
For $d=2$ the right-hand side is at least $4$, and for $d=3$ it is at least $5$,
since $s\ge8$. For $d\ge4$, using $2s\ge d(d+1)$ gives $n-p\ge d^2-5\ge2d-1$.
Thus we can delete a vertex of degree $d$ and $2d-1$ isolated vertices, removing
exactly $d$ edges.

Write $F'$ for the remaining graph and set $k'=k-d\ge1$.
For any surviving triple $T$, the induced graphs $F'[T]$ and $F[T]$
coincide. If $T$ spans at most one edge, deletion removes at most $d$
of the $k+1$ or more edges disjoint from $T$. At least $k'+1$
such edges remain, so the complement of $E(F')$ among the surviving
pairs is a $k'$-ftmv set by Lemma~\ref{lem:kneser-master}.
But $(n(F'),e(F'))$ is $(2k'+6,k'+5)$ or $(2k'+7,k'+4)$, respectively,
contradicting the induction hypothesis in the same family. This proves
the mutual upper bounds. The matching total lower bounds and
\eqref{eq:variety-order} give the common values.
\end{proof}

\begin{problem}\label{prob:kneser}
For $k\ge1$, determine $\mv{k}(K(n,2))$ and $\mvo{k}(K(n,2))$ as
functions of $n$ and $k$ throughout the range $7\le n\le2k+5$ with $k<\binom{n-3}{2}$. The mutual value at
$k=\binom{n-3}{2}-1$ is given by~\eqref{eq:kneser-last}.
\end{problem}

Observe, finally, that Lemma~\ref{lem:johnson-master} and Lemma~\ref{lem:kneser-master} describe
the $k$-ftmv sets of two complementary graphs in terms of the same object, a graph $H$ on $[n]$.
For $J(n,2)$ the mutual condition bounds $e(H[W])$ on each four-set $W$ for which $H[W]$
has a perfect matching. For $K(n,2)$ the witnesses for a triple lie entirely outside it.
Requiring the bound for every triple, as in the total variant, gives a covering condition.

%%%%%%%%%%%%%%%%%%%%%%%%%%%%%%%%%%%%%%%%%%
\section{Complete multipartite graphs}\label{sec:multipartite}
%%%%%%%%%%%%%%%%%%%%%%%%%%%%%%%%%%%%%%%%%%

Let $G=K_{n_1,\ldots,n_r}$ with $r\ge2$ nonempty parts
$V_1,\ldots,V_r$ of orders $n_1,\ldots,n_r$, and put $n=\sum_i n_i$.
Then $\diam(G)\le2$ and $\omega(G)=r$. All nonedges lie within parts.
For a given selection $X$, put
\[
 x_i=|V_i\cap X|,\qquad
 b_i=\sum_{j\ne i}(n_j-x_j)=n-n_i-(|X|-x_i).
\]
For \emph{every} pair of distinct vertices in $V_i$ the available
middle vertices are precisely the unselected vertices in the other
parts. Thus the same number $b_i$ serves every pair in that part.

\begin{theorem}\label{thm:multipartite}
The $k$-ftmv sets of $G$ are precisely the sets $X$ for which
$b_i\ge k+1$ whenever $x_i\ge2$. Equivalently,
\[
 \mv{k}(G)=\max\left\{\sum_{i=1}^r x_i:
 \begin{array}{l}
  x_i\in\{0,\ldots,n_i\}\quad(i\in[r]),\\
  x_i\ge2\ \Longrightarrow\ \sum_{j\ne i}x_j\le n-n_i-k-1
                         \quad(i\in[r])
 \end{array}\right\}.
\]
\end{theorem}

\begin{proof}
Two distinct vertices of $G$ are non-adjacent precisely when they
belong to the same part $V_i$. For such a pair $u,v$,
\[
 |(N_G(u)\cap N_G(v))\setminus X|
 = |(V(G)\setminus V_i)\setminus X|=b_i.
\]
The part contains at least two selected vertices exactly when $x_i\ge2$.
Lemma~\ref{lem:diam2} now gives the criterion. Every integer vector
in the stated ranges is realized by choosing $x_i$ vertices in each
part, so maximizing $\sum_i x_i$ gives the required number.
\end{proof}

\begin{proposition}\label{prop:multipartite-variety}
For the other three problems, a selection is feasible exactly when
$b_i\ge k+1$ for every index $i$ specified in the corresponding row.
\[
 \begin{array}{ll}
 \text{Total} & n_i\ge2,\\
 \text{Outer} & n_i\ge2\text{ and }x_i\ge1,\\
 \text{Dual} & x_i\ge2\text{ or }n_i-x_i\ge2.
 \end{array}
\]
If $G$ is non-complete, $\mvt{k}(G)$ is defined precisely for
$k<n-\max_i n_i$.
\end{proposition}

\begin{proof}
Within $V_i$, any pair suffices for the total condition to apply.
The outer condition requires at least one selected endpoint, and the
dual condition requires two vertices of the same selection status.
These requirements give the three rows.
At $X=\emptyset$ the minimum of $b_i$ over parts of size at least
two is $n-\max_i n_i$ whenever such parts exist.
\end{proof}

When all parts are singletons there is no constraint and all four
parameters equal $n$. In general, we can compute the four parameters
in polynomial time. Fix a target $q=|X|$. For mutual-visibility the
possible values in
part $i$ form the set
\[
 A_i(q)=\{0,1\}\cup\{x\in\mathbb Z:
             \max\{2,q-n+n_i+k+1\}\le x\le n_i\}.
\]
Starting from $D_0=\{0\}$, compute
$D_i=\{s+x:s\in D_{i-1},\,x\in A_i(q),\,s+x\le q\}$.
By construction, $D_i$ consists of the sums at most $q$ obtained by
choosing one value from each of $A_1(q),\ldots,A_i(q)$. Thus $q$ is
attainable precisely when $q\in D_r$. Trying
$q=n,n-1,\ldots,0$ gives the maximum. The same recurrence works
for the other variants by taking the allowed $x_i$ at fixed $q$
from Proposition~\ref{prop:multipartite-variety}. If no target is
attainable, the corresponding parameter is undefined. For two parts
we can determine $\mv{k}$ explicitly.

\begin{corollary}\label{cor:bipartite}
Let $2\le n_1\le n_2$, $n=n_1+n_2$, and $k\ge 0$. Then $\mv{k}(K_{n_1,n_2})$ is the maximum of the
quantities listed below, each of them being taken into account only if its side condition holds:
\begin{equation*}
\mv{k}(K_{n_1,n_2}) \;=\; \max \left\{
\begin{array}{ll}
2, & \\[4pt]
n-2k-2, & \text{if } n_1\ge k+3,\\[4pt]
n_2+\min\{1,\,n_1-k-1\}, & \text{if } n_1\ge k+1,\\[4pt]
n_1+\min\{1,\,n_2-k-1\}, & \text{if } n_2\ge k+1.
\end{array}
\right.
\end{equation*}
\end{corollary}

\begin{proof}
We apply Theorem~\ref{thm:multipartite} with $r=2$; the condition reads: if $x_1\ge2$ then
$x_2\le n_2-k-1$, and if $x_2\ge 2$ then $x_1\le n_1-k-1$. We distinguish four cases according to
whether $x_1,x_2$ are at least $2$.

If $x_1\ge2$ and $x_2\ge2$, then $x_1\le n_1-k-1$ and $x_2\le n_2-k-1$, so $|X|\le n-2k-2$, and this
is attained provided $n_1-k-1\ge2$, i.e.\ $n_1\ge k+3$.

If $x_1\le 1$ and $x_2\ge 2$, then $x_1\le n_1-k-1$ (so the case is feasible only if
$n_1\ge k+1$) and $x_2\le n_2$; the best choice is $x_1=\min\{1,n_1-k-1\}$, $x_2=n_2$.

The case $x_1\ge2$, $x_2\le1$ is symmetric and yields $x_1=n_1$, $x_2=\min\{1,n_2-k-1\}$, feasible
only if $n_2\ge k+1$.

Finally, if $x_1\le1$ and $x_2\le1$ then $|X|\le2$, which is always achievable
by~\eqref{eq:omega-lower} since $\omega(K_{n_1,n_2})=2$.
\end{proof}

We conclude the section with some small instances. By Theorem~\ref{thm:multipartite} we have, for
instance,
$\big(\mv{k}(K_{3,3,3})\big)_{k\ge0}=(7,7,6,5,4,3,3,\dots)$,
$\big(\mv{k}(K_{2,2,2,2})\big)_{k\ge0}=(7,6,5,4,4,\dots)$ and
$\big(\mv{k}(K_{2,5})\big)_{k\ge0}=(6,5,3,3,2,2,\dots)$; these sequences, as well as the
characterizations of Theorem~\ref{thm:multipartite} and Proposition~\ref{prop:multipartite-variety}
on several other small instances, have been confirmed with the integer program of
Section~\ref{sec:diam2}. Note also that $K_{2,2,2}$ illustrates
Proposition~\ref{prop:dual-exist}: its complement is bipartite, and indeed
$\big(\mvd{k}(K_{2,2,2})\big)_{k\ge0}=(5,4,3,3,\dots)$ is defined for every $k$, whereas
$\mvt{k}(K_{2,2,2})$ is defined only for $k\le 3$.

%%%%%%%%%%%%%%%%%%%%%%%%%%%%%%%%%%%%%%%%%%
\section{Concluding remarks}\label{sec:conclusion}
%%%%%%%%%%%%%%%%%%%%%%%%%%%%%%%%%%%%%%%%%%

In diameter two, a single local quantity, the number of common
neighbours outside $X$, governs all four forms of fault-tolerant
mutual-visibility. The structure of these common neighbourhoods
determines the resulting extremal problem. In $J(n,2)$, each additional
fault tightens a restriction on four vertices of the auxiliary graph.
In $K(n,\ell)$, the same increase in fault tolerance raises the required
multiplicity of a covering in the total variant. For sufficiently large
$n$, the covering construction is optimal for all four variants.

For $K(n,2)$ with $k\ge1$, Theorem~\ref{thm:kneser-frontier} determines all four
parameters for $n\ge2k+6$. Problem~\ref{prob:kneser} asks for a general formula for the mutual
and outer parameters below that range. For $\ell\ge3$, the interval
$3\ell-1\le n<\ell(2\ell+k)$ includes cases in which the total
variant leads to covering numbers whose exact values are generally unknown. For connected Kneser
graphs with $n<3\ell-1$ and for Johnson graphs $J(n,\ell)$ with $3\le\ell\le n/2$, the diameter
exceeds two. Extending the results for $k=0$ in~\cite{boruzanli-2024} to these graphs requires
accounting for shortest paths with more than one internal vertex.

Which other graph families admit a forbidden-subgraph description
at successive fault levels? For $J(n,2)$ a further question is to
determine the asymptotic behaviour of $f(n)$ and $d(n)$
(Remarks~\ref{rem:hierarchy} and~\ref{rem:dn}).

A related question concerns the graphs attaining $k^*(G)=\kg(G)$.
All Kneser graphs of diameter two attain this bound. For $n\ge5$,
$J(n,2)$ attains it exactly when $3\mid n$ (Remark~\ref{rem:gp-johnson}). By
Corollary~\ref{cor:gp}, a connected non-complete strongly regular graph attains the bound if and only if its general
position number exceeds its clique number. Which strongly regular graphs have this property?
For the dual variant, the existence question remains open in general for $\kgm(G)\le k<\kg(G)$. For the total variant, Cartesian and strong products
offer a setting in which to extend the known results for $k=0$~\cite{cicerone-2023,kuziak-2023}.

On distance-hereditary graphs the four classical variants admit explicit linear-time
algorithms~\cite{cicerone-2025a}. For fixed $k$, the existence of a linear-time algorithm
for $\mv{k}$ also follows from a logical formulation. For each non-adjacent $u,v\in X$,
delete $X\setminus\{u,v\}$ and any set of at most $k$ further vertices outside $X$.
If $u$ and $v$ remain connected, their component is a connected induced subgraph of $G$
and therefore preserves $d_G(u,v)$. By the characterization in Section~\ref{sec:notation},
it suffices to test connectivity after every such deletion. For fixed $k$ this condition is
expressible in monadic second-order logic on vertex sets: the bound on the deletion set
excludes $k+1$ distinct members, and connectivity excludes a partition of the remaining vertices
that separates $u,v$ and has no edge across it. Distance-hereditary graphs admit a
$3$-expression computable in linear time~\cite{golumbic-rotics}. Maximizing $|X|$ subject to
this condition thus takes linear time for fixed $k$ by~\cite{courcelle-makowsky-rotics}.
Can $\mv{k}$ be computed in polynomial time on this class when $k$ is part of the input?

For graphs of diameter at least three, the classical problem admits no
polynomial-time approximation within $n^{1/3-\varepsilon}$ for any fixed
$0<\varepsilon<1/3$, unless $\mathrm{P}=\mathrm{NP}$~\cite{bilo-2026}.
Does the same bound hold for $\mv{k}$ at each fixed $k\ge1$
(cf.~\cite{ftmv-2026})?

\section*{Declaration of generative AI and AI-assisted technologies in the writing process}
The author used Claude (Anthropic) and ChatGPT (OpenAI)
to help review mathematical arguments, revise proofs,
check finite computations, and edit the exposition. The author takes
full responsibility for the manuscript.


\begin{thebibliography}{99}
\setlength{\itemsep}{3pt plus 1pt minus 1pt}

\bibitem{ameur-2000}
W.~Ben-Ameur,
Constrained length connectivity and survivable networks,
Networks 36 (2000) 17--33.
\doie{10.1002/1097-0037(200008)36:1\%3C17::AID-NET3\%3E3.0.CO;2-Z}{10.1002/1097-0037(200008)36:1<17::AID-NET3>3.0.CO;2-Z}

\bibitem{bilo-2026}
D.~Bil\`o, A.~{Di Fonso}, G.~{Di Stefano}, S.~Leucci,
On the approximability of graph visibility problems,
Theoret.\ Comput.\ Sci.\ 1067 (2026) Paper 115766.
\doi{10.1016/j.tcs.2026.115766}

\bibitem{boruzanli-2024}
G.~Boruzanl\i{} Ekinci, Cs.~Bujt\'as,
Mutual-visibility problems in Kneser and Johnson graphs,
Ars Math.\ Contemp.\ 25 (2025) \#P3.07.
\doi{10.26493/1855-3974.3344.4c8}

\bibitem{brouwer-2022}
A.E.~Brouwer, H.~Van Maldeghem,
Strongly Regular Graphs,
Cambridge University Press, Cambridge, 2022.
\doi{10.1017/9781009057226}

\bibitem{Bujtas-2025}
Cs.~Bujt\'{a}s, S.~Klav\v{z}ar, J.~Tian,
Total mutual-visibility in {H}amming graphs,
Opuscula Math.\ 45 (2025) 63--78.
\doi{10.7494/OpMath.2025.45.1.63}
\bibitem{cera-2025}
M.~Cera L\'opez, P.~Garc\'ia-V\'azquez, J.C.~Valenzuela-Tripodoro, I.G.~Yero,
The $k$-distance mutual-visibility problem in graphs,
Bull.\ Malays.\ Math.\ Sci.\ Soc.\ 48 (2025) Paper 25.
\doi{10.1007/s40840-024-01811-3}
\bibitem{cicerone-2025b}
S.~Cicerone, A.~{Di Fonso}, G.~{Di Stefano}, A.~Navarra, F.~Piselli,
Mutual and total mutual visibility in hypercube-like graphs,
Appl.\ Math.\ Comput.\ 491 (2025) Paper 129216.
\doi{10.1016/j.amc.2024.129216}

\bibitem{cicerone-2025a}
S.~Cicerone, G.~{Di Stefano},
Characterizing and computing in linear time mutual-visibility parameters in distance-hereditary graphs,
Discrete Appl.\ Math.\ 376 (2025) 359--373.
\doi{10.1016/j.dam.2025.07.026}

\bibitem{CiDiDrHeKlYe-2023}
S.~Cicerone, G.~{Di Stefano}, L.~Dro\v{z}\dj ek, J.~Hed\v{z}et, S.~Klav\v{z}ar, I.G.~Yero,
Variety of mutual-visibility problems in graphs,
Theoret.\ Comput.\ Sci.\ 974 (2023) Paper 114096.
\doi{10.1016/j.tcs.2023.114096}

\bibitem{cicerone-2023}
S.~Cicerone, G.~{Di Stefano}, S.~Klav\v{z}ar,
On the mutual visibility in Cartesian products and triangle-free graphs,
Appl.\ Math.\ Comput.\ 438 (2023) Paper 127619.
\doi{10.1016/j.amc.2022.127619}

\bibitem{cicerone-2024b}
S.~Cicerone, G.~{Di Stefano}, S.~Klav\v{z}ar, I.G.~Yero,
Mutual-visibility problems on graphs of diameter two,
European J.\ Combin.\ 120 (2024) Paper 103995.
\doi{10.1016/j.ejc.2024.103995}

\bibitem{ftmv-2026}
S.~Cicerone, G.~{Di Stefano}, S.~Klav\v{z}ar, G.~Zhang,
Fault-tolerant mutual-visibility: complexity and solutions for grid-like networks,
Networks (2026).
\doi{10.1002/net.70074}

\bibitem{courcelle-makowsky-rotics}
B.~Courcelle, J.A.~Makowsky, U.~Rotics,
Linear time solvable optimization problems on graphs of bounded clique-width,
Theory Comput.\ Syst.\ 33 (2000) 125--150.
\doi{10.1007/s002249910009}

\bibitem{distefano-2022}
G.~{Di Stefano},
Mutual visibility in graphs,
Appl.\ Math.\ Comput.\ 419 (2022) Paper 126850.
\doi{10.1016/j.amc.2021.126850}

\bibitem{entringer-1977}
R.C.~Entringer, D.E.~Jackson, P.J.~Slater,
Geodetic connectivity of graphs,
IEEE Trans.\ Circuits and Systems CAS-24 (1977) 460--463.
\doi{10.1109/TCS.1977.1084370}

\bibitem{erdos-1962}
P.~Erd\H{o}s,
On a theorem of Rademacher--Tur\'an,
Illinois J.\ Math.\ 6 (1962) 122--127.
\doi{10.1215/ijm/1255631811}

\bibitem{erdos-1966}
P.~Erd\H{o}s, A.~R\'enyi, V.T.~S\'os,
On a problem of graph theory,
Studia Sci.\ Math.\ Hungar.\ 1 (1966) 215--235.

\bibitem{garnick-1993}
D.K.~Garnick, Y.H.H.~Kwong, F.~Lazebnik,
Extremal graphs without three-cycles or four-cycles,
J.\ Graph Theory 17 (1993) 633--645.
\doi{10.1002/jgt.3190170511}

\bibitem{ghorbani-2021}
M.~Ghorbani, S.~Klav\v{z}ar, H.R.~Maimani, M.~Momeni, F.~Rahimi Mahid, G.~Rus,
The general position problem on Kneser graphs and on some graph operations,
Discuss.\ Math.\ Graph Theory 41 (2021) 1199--1213.
\doi{10.7151/dmgt.2269}

\bibitem{golumbic-1978}
M.C.~Golumbic,
Trivially perfect graphs,
Discrete Math.\ 24 (1978) 105--107.
\doi{10.1016/0012-365X(78)90178-4}

\bibitem{golumbic-rotics}
M.C.~Golumbic, U.~Rotics,
On the clique-width of some perfect graph classes,
Internat.\ J.\ Found.\ Comput.\ Sci.\ 11 (2000) 423--443.
\doi{10.1142/S0129054100000260}

\bibitem{gordon-2006}
D.M.~Gordon, D.R.~Stinson,
Coverings,
in: C.J.~Colbourn, J.H.~Dinitz (Eds.), Handbook of Combinatorial Designs, 2nd ed., Chapman \&
Hall/CRC, Boca Raton, FL, 2006, pp.\ 365--372.

\bibitem{gyarfas-2002}
A.~Gy\'arf\'as, A.~Hubenko, J.~Solymosi,
Large cliques in $C_4$-free graphs,
Combinatorica 22 (2002) 269--274.
\doi{10.1007/s004930200012}

\bibitem{hoffman-1960}
A.J.~Hoffman, R.R.~Singleton,
On Moore graphs with diameters 2 and 3,
IBM J.\ Res.\ Develop.\ 4 (1960) 497--504.
\doi{10.1147/rd.45.0497}
\bibitem{illingworth-2021}
F.~Illingworth,
Graphs with no induced $K_{2,t}$,
Electron.\ J.\ Combin.\ 28 (2021) Paper P1.19.
\doi{10.37236/9223}
\bibitem{kuziak-2023}
D.~Kuziak, J.A.~Rodr\'{\i}guez-Vel\'{a}zquez,
Total mutual-visibility in graphs with emphasis on lexicographic and Cartesian products,
Bull.\ Malays.\ Math.\ Sci.\ Soc.\ 46 (2023) Paper 197.
\doi{10.1007/s40840-023-01590-3}

\bibitem{lovasz-1978}
L.~Lov\'{a}sz, V.~Neumann-Lara, M.~Plummer,
Mengerian theorems for paths of bounded length,
Period.\ Math.\ Hungar.\ 9 (1978) 269--276.
\doi{10.1007/BF02019432}
\bibitem{ma-yang-2025}
J.~Ma, T.~Yang,
On extremal numbers of the triangle plus the four-cycle,
Forum Math.\ Sigma 13 (2025) Paper e154.
\doi{10.1017/fms.2025.10100}
\bibitem{manuel-2018}
P.~Manuel, S.~Klav\v{z}ar,
A general position problem in graph theory,
Bull.\ Aust.\ Math.\ Soc.\ 98 (2018) 177--187.
\doi{10.1017/S0004972718000473}

\bibitem{nauty}
B.D.~McKay, A.~Piperno,
Practical graph isomorphism, II,
J.\ Symbolic Comput.\ 60 (2014) 94--112.
\doi{10.1016/j.jsc.2013.09.003}

\bibitem{nagy-2026}
Z.L.~Nagy,
Dense graphs of girth five,
preprint (2026), \href{https://arxiv.org/abs/2612.27630}{arXiv:2612.27630}.

\bibitem{turan-1941}
P.~Tur\'an,
On an extremal problem in graph theory (in Hungarian),
Mat.\ Fiz.\ Lapok 48 (1941) 436--452.

\bibitem{valencia-2005}
M.~Valencia-Pabon, J.-C.~Vera,
On the diameter of Kneser graphs,
Discrete Math.\ 305 (2005) 383--385.
\doi{10.1016/j.disc.2005.10.001}

\bibitem{yan-2025}
J.~Yan, X.~Zhan,
The Tur\'an number of book graphs,
Indian J.\ Pure Appl.\ Math.\ 56 (2025) 140--149.
\doi{10.1007/s13226-023-00467-2}

\end{thebibliography}
\end{document}